%% file: main.tex
\documentclass[dvipsnames,DIV=12]{scrartcl}
\input{settings.tex}
\input{macros.tex}

\title{\LARGE A Sketched Block Jacobi--Davidson Method for\\Large-Scale Symmetric Eigenvalue Problems}

\author[1]{Massimiliano Fasi}
\author[2]{Stefan Güttel}
\author[3]{Jingyu Liu}
\author[1]{Yuqi Liu}
\affil[1]{School of Computer Science, University of Leeds, Woodhouse Lane, Leeds LS2 9JT, United Kingdom}
\affil[2]{Department of Mathematics, University of Manchester, Oxford Road, Manchester M13 9PL, United Kingdom}
\affil[3]{School of Mathematical Sciences, Fudan University, 220 Handan Road, Shanghai 200433, China}
\date{December 19, 2026}

\begin{document}

\maketitle

\input{abstract.tex}
\input{introduction.tex}

\input{preliminary.tex}

\input{algorithm.tex}

\input{convergence.tex}
\input{experiment.tex}
\input{conclusion.tex}
\input{acknowledgment.tex}

\bibliographystyle{plainurl}
\bibliography{references}

\end{document}

\maketitle

\input{supplement.tex}

%% file: settings.tex
\usepackage{amsmath,amssymb,amsthm,bm}
\usepackage[a4paper]{geometry}
\usepackage{graphicx}
\usepackage[T1]{fontenc}
\usepackage{longtable}
\usepackage{multirow}
\usepackage{nicematrix}
\usepackage{authblk}
\usepackage{cite}
\usepackage{lscape}

\usepackage[ruled,vlined,linesnumbered,algo2e,algonl]{algorithm2e}

\usepackage[colorlinks,
linkcolor=MidnightBlue,
citecolor=ForestGreen]{hyperref}
\usepackage{cleveref}
\usepackage{aliascnt}

\graphicspath{{figs/}}

\input{tikz.tex}

\newenvironment{keywords}{\medskip\textbf{Keywords:}}{}

\newenvironment{MSCcodes}{\medskip\textbf{AMS subject classifications (2020).}}{}

\theoremstyle{plain}
\newtheorem{theorem}{Theorem}

\newaliascnt{lemma}{theorem}
\newtheorem{lemma}[lemma]{Lemma}
\aliascntresetthe{lemma}

\newaliascnt{proposition}{theorem}

\aliascntresetthe{proposition}

\newaliascnt{corollary}{theorem}

\aliascntresetthe{corollary}

\newaliascnt{assumption}{theorem}
\newtheorem{assumption}[assumption]{Assumption}
\aliascntresetthe{assumption}

\theoremstyle{definition}

\theoremstyle{remark}

\definecolor{bkgndcolor}{rgb}{1,1,1}
\definecolor{bkgndcolor}{rgb}{0.78,0.93,0.8}

\usepackage{tcolorbox}
\tcbuselibrary{skins}
\tcbuselibrary{breakable}
\tcbset{shield externalize}

%% file: tikz.tex
\usepackage{pgfplots}
\pgfplotsset{compat=1.18}

\usepackage{csvsimple}
\usepackage{pgfplotstable}
\newcommand{\pgfplotstabular}[1]{\begin{tabular}{@{}#1@{}}}
\usepackage{booktabs}
\pgfplotstableset{
  begin table=\pgfplotstabular,
  col sep=comma,
  booktabs/.style={
  every head row/.style={before row=\toprule, after row=\midrule},
  every last row/.style={after row=\bottomrule}
  },
  count column/.style={
  column name={#1},
  column type=r, fixed, precision=0, 1000 sep={\,}
  },
  spectral column/.style={
  column name={#1},
  sci, sci zerofill, precision=1, sci sep align=c,
  column type={r@{\hspace{0.08em}}l}
  }
}

\usepgfplotslibrary{groupplots}
\pgfplotsset{
  residual linewidth/.initial=1.2pt,
  residual gridwidth/.initial=0.3pt
}
\pgfplotscreateplotcyclelist{residuals}{%
  {Cyan,solid,
    mark=*,
    mark size=1.5pt,
    mark options={solid},
    mark repeat=15,mark phase=1},
  {RoyalBlue,dashed,
    mark=square*,
    mark size=1.8pt,
    mark options={solid,fill=White},
    mark repeat=15,mark phase=4},
  {PineGreen,dotted,
    mark=triangle*,
    mark size=2pt,
    mark options={solid,fill=White},
    mark repeat=15,mark phase=7},
  {BurntOrange,dash pattern=on 6pt off 2.5pt,
    mark=diamond*,
    mark size=2pt,
    mark options={solid,fill=White},
    mark repeat=15,mark phase=10},
  {RedViolet,dashdotted,
    mark=x,
    mark size=2pt,
    mark options={solid},
    mark repeat=15,mark phase=13}%
}

\newcommand{\residualplot}[3]{%
  \nextgroupplot[
    title={$\beta=#2,\ \nu=#3$},
    title style={
      at={(axis description cs:0.5,1)},
      anchor=south,
      yshift=2pt
    }
  ]
  \addplot table[col sep=comma,x=iteration,y=BJD]
    {data/#1_beta_#2_nu_#3.csv};
  \addplot table[col sep=comma,x=iteration,y=blkdiag_sRR]
    {data/#1_beta_#2_nu_#3.csv};
  \addplot table[col sep=comma,x=iteration,y=blkdiag_sHRR]
    {data/#1_beta_#2_nu_#3.csv};
  \addplot table[col sep=comma,x=iteration,y=coupled_sRR]
    {data/#1_beta_#2_nu_#3.csv};
  \addplot table[col sep=comma,x=iteration,y=coupled_sHRR]
    {data/#1_beta_#2_nu_#3.csv};
}

\newcommand{\residuallegend}{%
  \begin{tikzpicture}
    \begin{axis}[
      hide axis,
      scale only axis,
      width=1mm,
      height=1mm,
      xmin=0,xmax=1,ymin=0,ymax=1,
      clip=true,
      cycle list name=residuals,
      legend columns=3,
      legend cell align=left,
      legend style={
        draw=black,
        font=\small,
        column sep=1ex
      },
      legend image post style={
        line width=\pgfkeysvalueof{/pgfplots/residual linewidth},
        mark repeat=2,
        mark phase=2
      }
    ]
      \pgfplotsinvokeforeach{1,...,5}{%
        \addplot coordinates {(2,2) (3,3)};
      }
      \legend{\bjd, \sbjdd\srr, \sbjdd\shrr,
        \sbjdc\srr, \sbjdc\shrr}
    \end{axis}
  \end{tikzpicture}%
}

\newcommand{\residualgrid}[5]{%
  \begin{figure}[t]
    \begin{tikzpicture}
      \begin{groupplot}[
        group style={
          group name = residuals,
          group size=3 by 3,
          horizontal sep=5mm,
          vertical sep=9mm,
          xlabels at=edge bottom,
          ylabels at=edge left,
          xticklabels at=edge bottom,
          yticklabels at=edge left
        },
        width=0.36\linewidth,
        height=0.34\linewidth,
        ymode=log,
        xmin=#2,xmax=#3,
        ymin=#4,ymax=#5,
        max space between ticks=20,
        try min ticks=5,
        try min ticks log=5,
        grid=both,
        grid style={line width=\pgfkeysvalueof{/pgfplots/residual gridwidth}},
        unbounded coords=jump,
        cycle list name=residuals,
        every axis plot/.append style={
          line width=\pgfkeysvalueof{/pgfplots/residual linewidth}
        },
        every axis title/.style={font=\small},
      ]
        \residualplot{#1}{3}{4}
        \residualplot{#1}{3}{8}
        \residualplot{#1}{3}{16}
        \residualplot{#1}{4}{4}
        \residualplot{#1}{4}{8}
        \residualplot{#1}{4}{16}
        \residualplot{#1}{5}{4}
        \residualplot{#1}{5}{8}
        \residualplot{#1}{5}{16}
      \end{groupplot}
      \node[anchor=north, yshift=-2pt]
      at (residuals c2r3.south |- current bounding box.south)
      {Iteration};
      \node[rotate=90, anchor=south, xshift=-2pt]
      at (current bounding box.west |- residuals c1r2.west)
      {Relative residual};
    \end{tikzpicture}
    \vspace{4mm}
    \residuallegend
    \caption{Residual profiles of \bjd, \sbjdd, and \sbjdc{} on \texttt{#1}
    for up to #3 outer iterations.
    Rows correspond to $\beta = 3, 4, 5$ from top to bottom,
    and columns to $\nu = 4, 8, 16$ from left to right.
    The curves show $\resnorm$ and $\skresnorm$
    for \bjd{} and for the sketched BJD
    variants, respectively.
  }
  \label{fig:JD_#1_res}
  \end{figure}}

\usetikzlibrary{patterns,calc}

\tikzset{
  runtime hatch/.style 2 args={preaction={fill=#1!35,draw=none},
    draw=black!85,line width=.25pt,pattern color=#1!75!black,pattern=#2},
  runtime correction/.style={runtime hatch={ForestGreen}{north east lines}},
  runtime orth/.style={runtime hatch={Cerulean}{horizontal lines}},
  runtime rr/.style={runtime hatch={BrickRed}{north west lines}},
  runtime basis/.style={runtime hatch={Goldenrod}{vertical lines}},
  runtime residual/.style={runtime hatch={RoyalBlue}{dots}},
  runtime other/.style={runtime hatch={Plum}{crosshatch}},
}
\pgfplotsset{runtime axis/.style={
  scale only axis,width=11.25cm,height=2.8cm,
  ybar stacked,bar width=1,bar shift=0pt,xmin=0,ymin=0,
  enlarge x limits=false,enlarge y limits={upper,value=.05},
  axis x line*=bottom,axis y line*=left,
  axis line style={black!75,line width=.4pt},
  tick align=outside,tick style={black!65},major tick length=2pt,
  ymajorgrids,grid style={black!15,dotted},%
  try min ticks = 6,
  scaled y ticks=false,
  yticklabel={\pgfmathparse{100*\tick}\pgfmathprintnumber[fixed,precision=0]{\pgfmathresult}\%},
  ylabel={Runtime relative to \bjd},xlabel={Matrix},
  label style={font=\small},tick label style={font=\small},
  xticklabel style={font=\ttfamily,rotate=35,anchor=east,yshift=-3pt},
  title style={font=\small,yshift=-1pt},
  set layers=standard,
}}

\newcommand{\rtplot}[4][]{%
  \nextgroupplot[title={$\beta=#3,\ \nu=#4$},#1]
  \pgfplotsinvokeforeach{other,residual,basis,rr,orth,correction}{%
    \gdef\rtcoords{}%
    \foreach \rtrow in {0,...,\rtlast}{%
      \foreach \rtmethod/\rtoffset in {BJD/1,sRR/2,sHRR/3}{%
        \pgfplotstablegetelem{\rtrow}{\rtmethod _##1}\of#2%
        \xdef\rtcoords{\rtcoords(\number\numexpr4*\rtrow+\rtoffset\relax,\pgfplotsretval)}%
      }%
    }%
    \edef\rtadd{\noexpand\addplot[runtime ##1] coordinates {\rtcoords};}\rtadd
  }%
}
\newcommand{\rtitem}[2]{%
  \tikz[baseline={([yshift=-.5ex]current bounding box.center)}]
    {\path[runtime #1] (0,0) rectangle (4.5mm,2.7mm);}%
  \hspace{.35em}\strut#2%
}

\newcommand{\rtgroup}[4]{%
  \begin{tikzpicture}
    \pgfplotstableread[col sep=comma]{#1}\rta
    \pgfplotstableread[col sep=comma]{#2}\rtb
    \pgfplotstableread[col sep=comma]{#3}\rtc
    \pgfplotstablegetrowsof{\rta}%
    \edef\rtlast{\number\numexpr\pgfplotsretval-1\relax}%
    \begin{groupplot}[runtime axis,
      xmax/.expanded={\number\numexpr4*\rtlast+4\relax},
      xtick/.expanded={2,6,...,\number\numexpr4*\rtlast+2\relax},
      xticklabels from table={\rta}{matrix},
      group style={group size=1 by 3,vertical sep=1cm,x descriptions at=edge bottom}]
      \rtplot{\rta}{3}{#4}
      \rtplot{\rtb}{4}{#4}
      \rtplot{\rtc}{5}{#4}
    \end{groupplot}
    \node[anchor=south,font=\small] at ([yshift=1mm]current bounding box.north)
      {Each group, left to right: BJD, sBJD-blkdiag (sRR), sBJD-blkdiag (sHRR)};
    \node[anchor=north,draw=black!75,line width=.4pt,inner sep=5pt,font=\small]
      at ([yshift=-3mm]current bounding box.south) {%
      \begin{tabular}{@{}lll@{}}
        \rtitem{correction}{Correction}&\rtitem{orth}{Orthogonalization/Whitening}&
        \rtitem{rr}{RR/sRR/sHRR}\\[2pt]
        \rtitem{basis}{Basis update}&\rtitem{residual}{Residual}&\rtitem{other}{Other}
      \end{tabular}};%
  \end{tikzpicture}%
  \caption{Runtime breakdown for the ten test problems.
  From top to bottom, rows show $\beta=3$, $4$, and $5$.
  For each test case, the bars represent, from left to right, \bjd,
  \sbjdd\srr{}, and \sbjdd\shrr{} with $\nu=#4$.
  Percentages are relative to the \bjd{} total for each group.
  ``Correction'' covers setup and approximate solves.
  ``Orthogonalization/Whitening'' covers basis orthonormalization or whitening.
  ``RR/sRR/sHRR'' covers extraction.
  For sketched BJD variants, these two stages include the final QR factorization and RR extraction, respectively.
  ``Basis update'' covers basis and sketch updates.
  ``Residual'' covers convergence checks.
  ``Other'' covers all remaining operations.}
}

%% file: macros.tex
\SetAlCapHSkip{0pt}
\DontPrintSemicolon
\SetNlSty{normalfont}{}{}
\SetKwProg{Fn}{function}{}{end function}

\SetKwInOut{KwParams}{Parameters}

\makeatletter
\let\orig@algocf@nl@sethref\algocf@nl@sethref
\renewcommand{\algocf@nl@sethref}[1]{%
  \orig@algocf@nl@sethref{#1}%
  \gdef\@currentcounter{AlgoLine}%
}
\makeatother
\SetNlSkip{0.5em}

\crefname{AlgoLine}{line}{lines}
\Crefname{AlgoLine}{Line}{Lines}
\crefname{line}{line}{lines}
\Crefname{line}{Line}{Lines}

\crefname{algocf}{algorithm}{algorithms}
\Crefname{algocf}{Algorithm}{Algorithms}
\crefalias{algocf}{algorithm}
\crefalias{AlgoLine}{line}

\crefname{assumption}{assumption}{assumptions}
\Crefname{assumption}{Assumption}{Assumptions}

\DeclareFontFamily{U}{mathx}{}
\DeclareFontShape{U}{mathx}{m}{n}{<-> mathx10}{}
\DeclareSymbolFont{mathx}{U}{mathx}{m}{n}
\DeclareMathAccent{\widecheck}{0}{mathx}{"71}
\makeatother

\DeclareMathOperator{\cond}{\kappa}
\DeclareMathOperator{\diag}{diag}

\DeclareMathOperator{\rank}{rank}

\DeclareMathOperator{\Span}{span}

\DeclareMathOperator{\sv}{\sigma}

\DeclareMathOperator{\dist}{dist}

\DeclareMathOperator{\sep}{sep}

\newcommand{\fro}{\mathsf F}

\newcommand*{\trans}{^{\top}}

\newcommand*{\pinv}{^{\dagger}}

\newcommand*{\abs}[1]{\lvert#1\rvert}
\newcommand*{\norm}[1]{\lVert#1\rVert}

\def\adots{\mathinner{\mkern2mu\raise1pt\hbox{.}\mkern2mu
    \raise4pt\hbox{.}\mkern2mu\raise7pt\hbox{.}\mkern1mu}}

\newcommand{\subroutine}[1]{\texttt{#1}}

\newcommand{\myend}{\texttt{end}}

\newcommand*{\Mat}[1]{\bm{#1}}
\newcommand*{\tMat}[1]{\widetilde{\Mat{#1}}}

\newcommand*{\bigO}{\mathcal{O}}

\newcommand*{\Indexset}[1]{\mathcal{#1}}

\newcommand*{\Subspace}[1]{\mathcal{#1}}

\newcommand{\ic}{\mathord{:}}

\newcommand*{\bbR}{\mathbb{R}}

\newcommand*{\zeromat}{\Mat{0}}

\newcommand*{\I}{\Mat{I}}
\newcommand*{\A}{\Mat{A}}
\newcommand*{\tA}{\tMat{A}}
\newcommand*{\szA}{m}

\newcommand*{\V}{\Mat{V}}
\newcommand*{\lam}{\lambda}
\newcommand*{\Lam}{\Mat{\Lambda}}

\newcommand*{\subspacedim}{n}
\newcommand*{\ev}{{\mathrm{ev}}}
\newcommand*{\ex}{{\mathrm{ex}}}
\newcommand*{\nev}{n_{\ev}}
\newcommand*{\nex}{n_{\ex}}

\newcommand*{\mynev}{\bar n_{\mathrm{ev}}}
\newcommand*{\mynex}{\bar n_{\mathrm{ex}}}

\renewcommand{\Gamma}{\varGamma}
\renewcommand{\Theta}{\varTheta}
\renewcommand{\Lambda}{\varLambda}
\renewcommand{\Pi}{\varPi}
\renewcommand{\Upsilon}{\varUpsilon}

\newcommand*{\X}{\Mat{X}}

\newcommand*{\AX}{\Mat{F}}

\newcommand*{\hX}{\widehat{\X}}

\newcommand*{\tX}{\widetilde{\X}}
\newcommand*{\tAX}{\widetilde{\AX}}

\newcommand*{\U}{\Mat{U}}

\newcommand*{\skmat}{\Mat{S}}
\newcommand*{\skdim}{s}

\newcommand*{\sksubspace}{\Subspace{U}}
\newcommand*{\skvec}{\Mat{u}}
\newcommand*{\skeps}{\varepsilon}

\newcommand*{\ze}{\zeta}

\newcommand*{\skX}{\tX}
\newcommand*{\skAX}{\tAX}
\newcommand*{\skwhX}{\tX_{\skmat}}
\newcommand*{\whX}{\X_{\skmat}}
\newcommand*{\whiteingR}{\Mat{G}}

\newcommand*{\constQR}{c_{\mathrm{QR}}}

\renewcommand*{\H}{\Mat{H}}
\newcommand*{\Z}{\Mat{Z}}
\newcommand*{\z}{\Mat{z}}
\renewcommand*{\th}{\theta}
\newcommand*{\Th}{\Mat{\Theta}}
\newcommand*{\T}{\Mat{T}}

\newcommand*{\Ap}{\A_{\mathrm{p}}}
\newcommand*{\Apsk}{\tA_{\mathrm{p}}}

\newcommand*{\Apskh}{\tA_{\mathrm{p}, \mathrm{h}}}

\renewcommand*{\r}{\Mat{r}}
\newcommand*{\R}{\Mat{R}}
\newcommand*{\tR}{\tMat{R}}

\newcommand*{\resnorm}{\rho}
\newcommand*{\skresnorm}{\rho_{\skmat}}

\newcommand*{\M}{\Mat{M}}

\newcommand*{\sHRRQ}{\Mat{Q}}
\newcommand*{\sHRRR}{\Mat{G}}

\newcommand*{\nmax}{n_{\max}}
\newcommand*{\Xev}{\X_{\ev}}
\newcommand*{\AXev}{\AX_{\ev}}
\newcommand*{\Thev}{\Th_{\ev}}
\newcommand*{\Tev}{\T_{\ev}}
\newcommand*{\Rev}{\R_{\ev}}
\newcommand*{\JDproj}{\Mat{\Pi}}
\newcommand*{\JDw}{\Mat{w}}
\newcommand*{\JDW}{\Mat{W}}
\newcommand*{\C}{\Mat{C}}

\newcommand*{\JDWnew}{\Mat{W}_{\skmat}}
\newcommand*{\sJDskWnew}{\tMat{W}_{\skmat}}

\newcommand*{\sJDproj}{\JDproj_{\skmat}}
\newcommand*{\sJDnumblock}{b}
\newcommand*{\ind}{\Indexset{J}}
\newcommand*{\sJDskW}{\tMat{W}}

\newcommand*{\skXev}{\skX_{\ev}}
\newcommand*{\skAXev}{\skAX_{\ev}}
\newcommand*{\skRev}{\tR_{\ev}}

\newcommand*{\sylkrydim}{k}
\newcommand*{\sylbasis}{\Mat{U}}
\newcommand*{\sylcoeff}{\Mat{C}}
\newcommand*{\sylfirst}{\Mat{E}_{1}}
\newcommand*{\sylbeta}{\Mat{\Gamma}}

\renewcommand*{\P}{\Mat{P}}
\newcommand*{\subspaceU}{\Subspace{U}}
\newcommand*{\search}{\mathrm{s}}
\newcommand*{\target}{\mathrm{t}}

\newcommand*{\tol}{\tau}

\newcommand*{\szfunc}{\subroutine{size}}
\newcommand*{\QRfunc}{\subroutine{qr\_econ}}

\newcommand*{\RRfunc}{\subroutine{RR}}
\newcommand*{\sRRfunc}{\subroutine{sRR}}
\newcommand*{\sHRRfunc}{\subroutine{sHRR}}
\newcommand*{\sRRtypefunc}{\subroutine{ext}}

\newcommand*{\BJDfunc}{\subroutine{BJD}}
\newcommand*{\sBJDblkdiagfunc}{\subroutine{sBJD\_blkdiag}}

\newcommand*{\iterind}[1]{^{[#1]}}

\newcommand*{\err}{\mathrm{err}}
\newcommand*{\eigs}{\mathrm{eigs}}

\newcommand*{\subspaceV}{\Subspace{V}}
\newcommand*{\subspaceX}{\Subspace{X}}
\newcommand*{\subspaceXev}{\subspaceX_{\ev}}

\newcommand*{\evgap}{\delta}
\newcommand*{\evwidth}{\omega}
\newcommand*{\specmid}{\mu}

\newcommand{\bjd}{BJD}

\newcommand{\sbjdd}{sBJD-blkdiag}
\newcommand{\sbjdc}{sBJD-coupled}
\newcommand{\srr}{\ (sRR)}
\newcommand{\shrr}{\ (sHRR)}

\newcommand*{\sklower}{\alpha_{\skeps}}
\newcommand*{\skupper}{\beta_{\skeps}}
\newcommand*{\skspnorm}{L}

\newcommand*{\other}{\mathrm{c}}
\newcommand*{\Xother}{\X_{\other}}
\newcommand*{\Tevother}{\T_{\ev, \other}}
\newcommand*{\Tother}{\T_{\other}}

\newcommand*{\sepbound}{\xi_{\mathrm{sep}}}

\newcommand*{\searcherr}{d}
\newcommand*{\selectederr}{d_{\ev}}
\newcommand*{\srrfactor}{\chi}

\newcommand*{\CXVone}{\Mat{\Gamma}}
\newcommand*{\errVoneX}{\Mat{\Upsilon}}
\newcommand*{\resXCVoneX}{\R_{\CXVone}}

\newcommand*{\CVoneXev}{\Mat{C}_{1, \ev}}
\newcommand*{\CVtwoXev}{\Mat{C}_{2, \ev}}

\newcommand*{\trXev}{\hX_{\ev}}
\newcommand*{\trTev}{\widehat{\T}_{\ev}}
\newcommand*{\trRev}{\widehat{\R}_{\ev}}
\newcommand*{\trsJDW}{\widehat{\JDW}}

\newcommand*{\CVtwotrXev}{\widehat{\Mat{C}}_{2, \ev}}

\newcommand*{\normtransCoeffevtwo}{\rho_{\ev}}

\newcommand*{\localradius}{\gamma}
\newcommand*{\localdenom}{\Delta_{\localradius}}
\newcommand*{\Y}{\Mat{Y}}
\newcommand*{\trY}{\widehat{\Y}}
\newcommand*{\CVtwotrY}{\Mat{\Phi}}

\newcommand*{\CsktrXevskVtwo}{\widetilde{\Mat{H}}_{\ev, 2}}
\newcommand*{\sylcorrC}{\Mat{K}}
\newcommand*{\trsylcorrC}{\widehat{\sylcorrC}}
\newcommand*{\sylcorrrhs}{\widehat{\Mat{L}}_{2, \ev}}
\newcommand*{\sylcorleftmat}{\Mat{B}_{2}}
\newcommand*{\domK}{\eta_{\ev}}

\newcommand*{\constcoupledquad}{C_{\mathrm{coupled}}}
\newcommand*{\iteridx}{k}

\newcommand*{\Dev}{\Mat{D}_{\ev}}
\newcommand*{\offdiagbound}{\phi_{\skeps}}

\newcommand*{\JDWc}{\JDW_{\mathrm{c}}}
\newcommand*{\JDWd}{\JDW_{\mathrm{d}}}
\newcommand*{\sylcorrCc}{\sylcorrC_{\mathrm{c}}}
\newcommand*{\sylcorrCd}{\sylcorrC_{\mathrm{d}}}
\newcommand*{\trsylcorrCc}{\trsylcorrC_{\mathrm{c}}}

\newcommand*{\sepMTev}{a}
\newcommand*{\sepMTevRHS}{\Mat{\Gamma}}

\newcommand*{\Yc}{\Y_{\mathrm{c}}}
\newcommand*{\Yd}{\Y_{\mathrm{d}}}

\newcommand*{\constdecoupledquad}{C_{\mathrm{decoupled}}}

%% file: abstract.tex
\begin{abstract}
We propose a sketched block Jacobi--Davidson~(sBJD) method
for computing a few eigenpairs of a large, sparse, symmetric matrix.
sBJD uses basis whitening to construct a well-conditioned basis for the
search subspace, extracts the approximate eigenvalues with a real Schur
formulation of either
sketched Rayleigh--Ritz~(sRR) or its harmonic variant~(sHRR), and computes the
new search directions using correction equations with sketched projectors.
A direct derivation in real Schur form
generally yields coupled correction equations.
The new method decouples these equations,
so that they can be solved independently in parallel.
The local convergence of sBJD with sRR extraction is at least quadratic
with coupled corrections and at least linear with decoupled corrections.
Numerical experiments show that sBJD with either sRR or sHRR extraction can
achieve final relative residuals of the same order of magnitude as the
prescribed tolerance while reducing total runtime by up to 51\% compared with
conventional BJD.
\end{abstract}

\begin{keywords}
symmetric eigenvalue problem,
Jacobi--Davidson method,
randomized eigensolver,
sketched Rayleigh--Ritz procedure
\end{keywords}

\begin{MSCcodes}
65F15, 65F50, 68W20
\end{MSCcodes}

%% file: introduction.tex
\section{Introduction}
\label{sec:introduction}

Let $\A \in \bbR^{\szA \times \szA}$ be a large sparse symmetric positive
definite~(SPD) matrix.
We consider the partial eigenvalue problem~(EVP)
\begin{equation}
  \label{eq:evp}
  \A \V = \V \Lam,
\end{equation}
where $\Lam \in \bbR^{\nev \times \nev}$ is a diagonal matrix containing the
$\nev$ eigenvalues of interest, and the columns of $\V \in \bbR^{\szA \times
  \nev}$ are the corresponding eigenvectors.
Our focus is on computing the $\nev$ smallest eigenpairs, with $\nev \ll \szA$.

We focus on the block Jacobi--Davidson~(BJD) method~\cite{rtka15},
which extends the Jacobi--Davidson~(JD) method to compute several
eigenpairs simultaneously.
BJD constructs a sequence of search subspaces, each represented by an
orthonormal basis~$\X$, from which approximate eigenpairs are extracted using
the Rayleigh--Ritz~(RR) procedure, which solves a small eigenvalue problem for
the projected matrix $\X\trans\A\X$.
To improve these approximations, at each iteration BJD computes new
\emph{correction directions} $\JDW$ by approximately solving a set of linear
equations, known as \emph{correction equations}.
The correction directions are orthogonalized against the current search basis
$\X$ and used to expand the search subspace, from which new approximate
eigenpairs are extracted.
We describe BJD in more detail in \cref{subsec:bjd}.

Orthogonalizing $\JDW$ and constructing the projected matrix $\X\trans\A\X$
involve inner products between vectors of length $\szA$, and these operations
become increasingly expensive as the matrix size and the search subspace
dimension grow.

To reduce these costs, we propose the sketched BJD~(sBJD) method described in
\cref{sec:sbjd}.
The key ingredient is a sketching matrix $\skmat$ designed to approximately
preserve the geometry of the subspace spanned by the columns of $\X$ and
$\A\X$.
sBJD replaces orthogonalization by basis whitening (see
\cref{subsec:whitening}) to construct a \emph{sketch-orthonormal} search
basis $\X$, meaning that $\skmat\X$ has orthonormal columns.
It also replaces the orthogonal projector in the correction equations
by a sketched projector and RR by either sketched RR~(sRR) or sketched
harmonic RR~(sHRR), both discussed in \cref{subsec:srr_shrr}.

sRR and sHRR construct the projected matrices from the sketches $\skmat\X$ and
$\skmat\A\X$, which are maintained throughout the iteration.
The sketched projected matrices are generally nonsymmetric even for the real
symmetric EVP~\eqref{eq:evp}, and we employ a real Schur decomposition to avoid
complex arithmetic~\cite{lili26}.
The off-diagonal blocks of the resulting upper quasi-triangular Schur factor
couple the correction equations associated with distinct Schur blocks.
In \cref{subsec:decoupled_corr}, we also consider a decoupled variant in which
the correction equations for individual Schur blocks can be solved
independently in parallel.

Sketching has been incorporated into a range of iterative
eigensolvers~\cite{degr25, bagr25,
  gkss26,
  gpbl26}.
Grigori, Park, and Simunec~\cite{gps26} developed a
randomized JD method for non-Hermitian EVPs by combining sketch-orthonormal
search bases, sketched extraction, and correction equations with sketched
projectors.
The method we propose is tailored to real symmetric matrices and works entirely
in real arithmetic.

In~\cref{sec:convergence}, we analyze the local convergence of sBJD with sRR
extraction.
Under suitable assumptions, we prove that the coupled variant converges at least
quadratically, while the decoupled variant converges at least linearly.
In~\cref{sec:experiments}, we compare sBJD using sRR and sHRR extraction with
conventional BJD on ten test problems.
sBJD reduces total runtime in most tested configurations, with savings of up to
$51\%$ relative to BJD.
In converged runs, the final relative residuals in the original space are of
the order of the prescribed tolerance of $10^{-10}$, and the scaled eigenvalue
errors measured against MATLAB's \texttt{eigs} results are below $10^{-11}$.
sHRR generally yields smoother residual decay than sRR.
For the smallest tested sketch factor, the decoupled variant of sBJD satisfies
the stopping criterion in all 30 configurations with sHRR, compared with 21
with sRR.

%% file: preliminary.tex
\section{Classical BJD and Sketching Techniques} \label{sec:preliminaries}

\subsection{The Classical BJD Method} \label{subsec:bjd}

Given an orthonormal search basis $\X \in \bbR^{\szA \times \subspacedim}$, the
RR procedure in \cref{alg:RR} chooses the projected matrix $\Ap$ so that the
residual $\A\X - \X\Ap$ is orthogonal to the subspace spanned by $\X$.
RR therefore constructs $\Ap = \X\trans \A \X$ and computes its eigendecomposition
$\Ap = \Z\Th\Z\trans$, with $\Th = \diag(\th_1, \ldots, \th_{n})$ and $\Z =
[\z_{1}, \ldots, \z_{n}]$.
The Ritz values $\th_{1} \le \th_{2} \le \cdots \le \th_{n}$ and Ritz vectors
$\X\z_j$ approximate the corresponding eigenvalues and eigenvectors of $\A$.
The $\nev$ desired Ritz vectors and the diagonal matrix of their Ritz values
are
\begin{equation*}
  \Xev = \X [\z_{1} \ldots \z_{\nev}],
  \qquad
  \Thev = \operatorname{diag}(\th_1,\ldots,\th_{\nev}).
\end{equation*}
To improve these approximations, BJD solves approximately the correction equation
\begin{equation}\label{eq:bjd_corr_matrix}
  \JDproj \A \JDW - \JDproj \JDW \Thev = -\JDproj \Rev,
  \qquad
  \JDproj \JDW = \JDW,
  \qquad
  \JDW = [\JDw_{1}, \ldots, \JDw_{\nev}],
\end{equation}
where the block residual and the orthogonal projector onto the complement of the
selected Ritz subspace are
\begin{equation}
  \label{eq:bjd_residual_projection}
  \Rev = \A \Xev - \Xev \Thev,
  \qquad
  \JDproj = \I_{\szA} - \Xev \Xev\trans.
\end{equation}
Since $\Thev$ is diagonal, the columns of $\JDW$ can be computed independently
in parallel, using a Krylov method such as GMRES~\cite{saad03}.

The BJD method is summarized in \cref{alg:JD}, where \QRfunc{} denotes the
economy-size (thin) QR factorization.

\begin{algorithm2e}[t]
\caption{Rayleigh--Ritz procedure}\label{alg:RR}
\Indm
\KwIn{Symmetric $\A$; orthonormal $\X$.}
\KwOut{Orthogonal $\Z$; diagonal $\Th$.}
\Indp
\Fn{$[\Z,\Th]=\RRfunc(\A,\X)$}{
  $\Ap\gets\X\trans\A\X$\;
  Compute an eigendecomposition $\Ap=\Z\Th\Z\trans$.\;
  Reorder $(\Th, \Z)$ so that the diagonal of $\Th$ is in nondecreasing order.\;
}
\end{algorithm2e}

\begin{algorithm2e}[t]
\caption{Block Jacobi--Davidson method}
\label{alg:JD}
\Indm
\KwIn{SPD matrix $\A$; initial search basis $\X\in\bbR^{\szA\times\nex}$.}
\KwParams{Number $\nev$ of desired eigenpairs; restart threshold $\nmax$.}
\KwOut{Approximate eigenpairs $(\V,\Lam)$.}
\Indp
\Fn{$[\V,\Lam]=\BJDfunc(\A,\X,\nev,\nex,\nmax)$}{
  $[\X,\sim]\gets\QRfunc(\X)$\;
  $[\Z,\Th]\gets\RRfunc(\A,\X)$\;
  $\X\gets\X\Z$\;
  $\Xev\gets\X(\ic,1\ic\nev)$, $\Thev\gets\Th(1\ic\nev,1\ic\nev)$\;
  $\Rev\gets\A\Xev-\Xev\Thev$\;
  \While{$\Rev$ does not satisfy the stopping criterion}{
    $\JDproj\gets\I_{\szA}-\Xev\Xev\trans$\;
    \For{$j=1,\ldots,\nev$ in parallel}{
      $\th_j\gets\Thev(j,j)$, $\r_j\gets\Rev(\ic,j)$\;
      Approximately solve $\JDproj(\A- \th_{j}
      \I_{\szA})\JDw_j=-\JDproj\r_{j}$ subject to $\JDproj\JDw_j=\JDw_j$\;
      \label{step:JD_corr}
    }
    $\JDW\gets[\JDw_1,\ldots,\JDw_{\nev}]$\;
    \If{$\szfunc(\X,2)+\nev>\nmax$}{
      $\X\gets\X(\ic,1\ic\nex)$\tcp*[r]{Restart}
      \label{step:JD_restart}
    }
    $[\JDW,\sim]\gets\QRfunc(\JDW-\X(\X\trans\JDW))$\;\label{step:JD_orth}
    $\X\gets[\X,\JDW]$\;\label{step:JD_expand}
    $[\Z,\Th]\gets\RRfunc(\A,\X)$\;\label{step:JD_RR}
    $\X\gets\X\Z$\;\label{step:JD_basis_update}
    $\Xev\gets\X(\ic,1\ic\nev)$, $\Thev\gets\Th(1\ic\nev,1\ic\nev)$\;
    \label{step:JD_trunc_ev}
    $\Rev\gets\A\Xev-\Xev\Thev$\;\label{step:JD_residual}
  }
  $\V\gets\Xev$, $\Lam\gets\Thev$\;
}
\end{algorithm2e}

\subsection{Basis Whitening} \label{subsec:whitening}

Basis whitening uses a small sketch to construct a well-conditioned basis
for a given subspace~\cite{roty08, natr24}.
For a distortion parameter $\skeps \in [0, 1)$,
a matrix $\skmat \in \bbR^{\skdim \times \szA}$
is an $\skeps$-subspace embedding for a subspace
$\sksubspace \subseteq \bbR^{\szA}$ if
\begin{equation}
\label{eq:subspace_embedding}
(1 - \skeps) \norm{\skvec}_{2}^{2}
\leq \norm{\skmat \skvec}_{2}^{2}
\leq (1 + \skeps) \norm{\skvec}_{2}^{2},
\qquad \skvec \in \sksubspace,
\end{equation}
where the sketch dimension $\skdim$ usually satisfies $\dim(\sksubspace) \leq
\skdim \ll \szA$.

A common choice of $\skmat$ is a sparse sign matrix~\cite{matr20,
  ygmb25}, in which each column has exactly $\ze$
nonzero entries, with positions chosen uniformly without replacement and values
independently set to $\pm 1/\sqrt{\ze}$ with equal probability.
For a fixed subspace $\sksubspace$, suitable choices of $\skdim$ and $\ze$
ensure that $\skmat$ satisfies~\eqref{eq:subspace_embedding} with high
probability~\cite{cnw16}.

If $\X \in \bbR^{\szA \times \subspacedim}$ has full column rank and $\skmat$ is
an $\skeps$-subspace embedding for $\Span\{\X\}$, then whitening computes a thin
QR factorization $\skX = \skmat \X = \skwhX \whiteingR$, where $\skwhX$ is
orthonormal and~$\whiteingR$ is nonsingular and upper triangular.
The transformed basis $\whX = \X \whiteingR^{-1}$ spans the same subspace as
$\X$ and is sketch-orthonormal since $\skmat \whX = \skwhX$.
By~\eqref{eq:subspace_embedding}, we have
\begin{equation*}
\frac{1}{\sqrt{1 + \skeps}}
\leq \sv_{\min}(\whX)
\leq \sv_{\max}(\whX)
\leq \frac{1}{\sqrt{1 - \skeps}},
\qquad
\cond_{2}(\whX)
\leq \sqrt{\frac{1 + \skeps}{1 - \skeps}},
\end{equation*}
where $\sv_{\min}(\cdot)$ and $\sv_{\max}(\cdot)$ denote the smallest and largest
singular values of a matrix, respectively, and $\cond_{2}(\cdot)$ denotes its
spectral condition number.
Thus $\whX$ is well-conditioned provided that $\skeps$ is not too close to $1$.

As discussed in~\cite[sect.~2.3]{lili26}, when $\skdim$ is a small
multiple of $\subspacedim$ and $\ze$ is a small constant independent of $\szA$
and $\subspacedim$, whitening requires $\szA \subspacedim^{2} + \bigO(\szA
\subspacedim + \subspacedim^{3})$ floating-point operations (flops).
The leading cost of orthogonalizing $\X$ is $\constQR \szA \subspacedim^{2}$,
where $\constQR = 2$ for classical Gram--Schmidt~(CGS) or modified
Gram--Schmidt~(MGS), and $\constQR = 4$ for CGS2~(CGS with one
reorthogonalization) or Householder QR with the orthonormal factor formed
explicitly~\cite[sect.~5.2]{gova13}.
Therefore, whitening reduces this leading cost by a factor of $2$--$4$ when $m
\gg n$.

\subsection{Sketched Rayleigh--Ritz Extraction} \label{subsec:srr_shrr}

Let $\X \in \bbR^{\szA \times \subspacedim}$ be sketch-orthonormal.
sRR~\cite{natr24} chooses $\Apsk$ so that $(\skmat
\X)\trans \bigl(\skmat(\A\X - \X\Apsk)\bigr) = \zeromat$, which gives $\Apsk = (\skmat
\X)\trans (\skmat \A \X)$.
\Cref{alg:sRR} forms $\Apsk$, computes the real Schur decomposition $\Apsk = \Z
\T \Z\trans$, where $\Z \in \bbR^{\subspacedim \times \subspacedim}$
is orthogonal and $\T \in \bbR^{\subspacedim \times \subspacedim}$ is upper quasi-triangular, and uses partial Schur
reordering~\cite{kres06} to move the blocks associated with the $\nex$
eigenvalues with smallest real parts to the leading positions, ordered by
nondecreasing real part.

\begin{algorithm2e}[t]
\caption{Sketched Rayleigh--Ritz with real Schur decomposition}
\label{alg:sRR}
\Indm
\KwIn{$\skX=\skmat\X$; $\skAX=\skmat\A\X$ for sketch-orthonormal $\X$.}
\KwParams{Number $\nex$ of eigenvalues to reorder.}
\KwOut{Orthogonal $\Z$; upper quasi-triangular $\T$.}
\Indp
\Fn{$[\Z,\T]=\sRRfunc(\skX,\skAX,\nex)$}{
  $\Apsk\gets\skX\trans\skAX$\;
  Compute a real Schur decomposition $\Apsk=\Z\T\Z\trans$.\;
  Select the Schur blocks corresponding to the $\nex$ leftmost eigenvalues.\;
  Reorder $(\Z,\T)$ with these blocks first, sorted by increasing real part.\;
}
\end{algorithm2e}

Harmonic RR~(HRR)~\cite{moze98} uses $\Span\{\A \X\}$
instead of $\Span\{\X\}$ as the test subspace.
sHRR chooses $\Apskh$ so that $(\skmat \A \X)\trans \bigl(\skmat(\A\X - \X\Apskh)\bigr) =
\zeromat$.
Let $\skmat \A \X$ have full column rank and let $\skmat \A \X = \sHRRQ \sHRRR$
be its thin QR factorization.
If $\sHRRQ\trans (\skmat \X)$ is nonsingular, then the sketched orthogonality
condition gives $\Apskh = \bigl(\sHRRQ\trans (\skmat \X)\bigr)^{-1} \sHRRR$.
As in sRR, \cref{alg:sHRR} computes and reorders the real Schur decomposition
of the projected matrix.
Alternatively, sHRR can be performed by solving the generalized eigenvalue
problem~(GEVP)
\begin{equation*}
(\skmat \A \X)\trans (\skmat \A \X) \Z
=
(\skmat \A \X)\trans (\skmat \X) \Z \T.
\end{equation*}

\begin{algorithm2e}[t]
\caption{\mbox{Sketched harmonic Rayleigh--Ritz with real Schur decomposition}}
\label{alg:sHRR}
\Indm
\KwIn{$\skX=\skmat\X$; $\skAX=\skmat\A\X$ for sketch-orthonormal $\X$ and nonsingular $\skX\trans\skAX$.}
\KwParams{Number $\nex$ of eigenvalues to reorder.}
\KwOut{Orthogonal $\Z$; upper quasi-triangular $\T$.}
\Indp
\Fn{$[\Z,\T]=\sHRRfunc(\skX,\skAX,\nex)$}{
  $[\sHRRQ,\sHRRR]\gets\QRfunc(\skAX)$\;
  $\Apskh\gets(\sHRRQ\trans\skX)^{-1}\sHRRR$\;
  Compute a real Schur decomposition $\Apskh=\Z\T\Z\trans$.\;
  Select the Schur blocks for the $\nex$ leftmost eigenvalues.\;
  Reorder $(\Z,\T)$ with these blocks first, sorted by increasing real part.\;
}
\end{algorithm2e}

Given the sketches $\skmat \X$ and $\skmat \A \X$, sRR and sHRR both require
$\bigO(\skdim \subspacedim^{2} + \subspacedim^{3})$ flops to compute $\Z$ and
$\T$ in the sketched and reduced spaces.
For $\skdim = \bigO(\subspacedim)$ and $\szA \gg \subspacedim$, the extraction
requires $\bigO(\subspacedim^{3})$ flops, a lower-order term relative to the
leading whitening cost $\szA \subspacedim^{2}$ in \cref{subsec:whitening}.

%% file: algorithm.tex
\section{The Sketched Block Jacobi--Davidson Method}
\label{sec:sbjd}

Our proposed sBJD method with decoupled correction equations
is given in \cref{alg:sBJD_blkdiag}.
The algorithm has the same structure as BJD in \cref{alg:JD}, with standard
orthogonalization replaced by basis whitening and RR replaced by sRR or sHRR.

Starting with the initial search basis $\X$, the algorithm computes the sketches,
whitens the basis, and applies sRR or sHRR.
We then select the leading Schur vectors approximating the target invariant
subspace and check convergence.

At each iteration, the correction equations~\eqref{eq:sbjd_corr_decoupled} are
solved independently in parallel on \cref{step:sBJD_blkdiag_corr}, using the
decoupled formulation~\eqref{eq:sbjd_corr_decoupled_impl}.
If appending the computed correction block $\JDW$ would increase the search
dimension beyond the restart threshold~$\nmax$, the search is restarted on
\cref{step:sBJD_blkdiag_restart} by retaining only the first $\mynex$ Schur
vectors.
The correction directions are used to expand the search space on
\cref{step:sBJD_blkdiag_whitening,step:sBJD_blkdiag_expand}, and on
\cref{step:sBJD_blkdiag_sRR} either sRR or sHRR is used to solve the reduced
problem.
Finally, the basis and its sketches are updated on
\cref{step:sBJD_blkdiag_basis_update}.
Convergence is monitored using the sketched block residual $\skRev = \skmat
\Rev$, which is computed on \cref{step:sBJD_blkdiag_residual}.

When the residual satisfies a convergence criterion, the algorithm
orthonormalizes~$\Xev$ and applies standard RR to obtain the final $\nev$
approximate eigenpairs.

We discuss the individual steps of the algorithm in more detail below.

\begin{algorithm2e}[!t]
\caption{\mbox{Sketched block Jacobi--Davidson method with decoupled correction}}
\label{alg:sBJD_blkdiag}
\Indm
\KwIn{Sketching matrix $\skmat$; SPD matrix $\A$;
  initial guess $\X\in\bbR^{\szA\times\nex}$.}
\KwParams{Number $\nev$ of desired eigenpairs; restart threshold $\nmax$;
  extraction routine $\sRRtypefunc\in\{\sRRfunc,\sHRRfunc\}$.}
\KwOut{Approximate eigenpairs $(\V,\Lam)$.}
\Indp
\Fn{$[\V,\Lam]=\sBJDblkdiagfunc(\skmat,\A,\X,\nev,\nex,\nmax,\sRRtypefunc)$}{
  $\skX\gets\skmat\X$, $\skAX\gets\skmat\A\X$\;
  $[\skX,\whiteingR]\gets\QRfunc(\skX)$,
  $\skAX\gets\skAX\whiteingR^{-1}$\;
  $[\Z,\T]\gets\sRRtypefunc(\skX,\skAX,\nex)$\;
  $\X\gets\X(\whiteingR^{-1}\Z)$, $\skX\gets\skX\Z$, $\skAX\gets\skAX\Z$\;
  Determine $\mynev$ from $\T$ and $\nev$.\;
  $\Xev\gets\X(\ic,1\ic\mynev)$, $\Tev\gets\T(1\ic\mynev,1\ic\mynev)$, $\skXev\gets\skX(\ic,1\ic\mynev)$, $\skAXev\gets\skAX(\ic,1\ic\mynev)$\;
  $\skRev\gets\skAXev-\skXev\Tev$\;
  \While{$\skRev$ does not satisfy the stopping criterion}{
    $\sJDproj\gets\I_{\szA}-\Xev\skXev\trans\skmat$\;
    $\AXev\gets\A\Xev$\;
    Let $\ind_1,\ldots,\ind_{\sJDnumblock}$ be the index sets
    of the Schur blocks of $\Tev$.\;
    \For{$j=1,\ldots,\sJDnumblock$ in parallel}{
      $\T_{j,j}\gets\Tev(\ind_j,\ind_j)$\;
      Approximately solve $\sJDproj\A\JDW_j-\sJDproj\JDW_j\T_{j,j}
      =-\sJDproj\AXev(\ic,\ind_j)$\newline
      subject to $\sJDproj\JDW_j=\JDW_j$.\;
      \label{step:sBJD_blkdiag_corr}
    }
    $\JDW\gets[\JDW_1,\ldots,\JDW_{\sJDnumblock}]$,
    $\sJDskW\gets\skmat\JDW$\;
    \If{$\szfunc(\X,2)+\mynev>\nmax$}{
      Determine $\mynex$ from $\T$ and $\nex$.\;
      $\X\gets\X(\ic,1\ic\mynex)$,
      $\skX\gets\skX(\ic,1\ic\mynex)$,
      $\skAX\gets\skAX(\ic,1\ic\mynex)$\;\label{step:sBJD_blkdiag_restart}
    }
    $\subspacedim\gets\szfunc(\X,2)$\;
    $\H\gets\skX\trans\sJDskW$,
    $[\sJDskW,\whiteingR]\gets\QRfunc(\sJDskW-\skX\H)$\;
    \label{step:sBJD_blkdiag_whitening}
    $\skX\gets[\skX,\sJDskW]$,
    $\skAX\gets[\skAX,(\skmat\A\JDW-\skAX\H)\whiteingR^{-1}]$\;
    \label{step:sBJD_blkdiag_expand}
    $[\Z,\T]\gets\sRRtypefunc(\skX,\skAX,\nex)$\;
    \label{step:sBJD_blkdiag_sRR}
    Determine $\mynev$ from $\T$ and $\nev$.\;
    $\C_{\JDW}\gets\whiteingR^{-1} \Z((\subspacedim+1)\ic\myend,\ic)$,
    $\C_{\X}\gets\Z(1\ic\subspacedim,\ic)-\H\C_{\JDW}$\;
    \label{step:sBJD_blkdiag_CX_CW}
    $\X\gets\X\C_{\X}+\JDW\C_{\JDW}$, $\skX\gets\skX\Z$, $\skAX\gets\skAX\Z$\;
    \label{step:sBJD_blkdiag_basis_update}
    $\Xev\gets\X(\ic,1\ic\mynev)$,
    $\Tev\gets\T(1\ic\mynev,1\ic\mynev)$,
    $\skXev\gets\skX(\ic,1\ic\mynev)$,
    $\skAXev\gets\skAX(\ic,1\ic\mynev)$\;
    \label{step:sBJD_blkdiag_trun_ev}
    $\skRev\gets\skAXev-\skXev\Tev$\;
    \label{step:sBJD_blkdiag_residual}
  }
  $[\X,\sim]\gets\QRfunc(\Xev)$\;
  $[\Z,\Th]\gets\RRfunc(\A,\X)$\;
  $\V\gets\X\Z(\ic,1\ic\nev)$, $\Lam\gets\Th(1\ic\nev,1\ic\nev)$\;
}
\end{algorithm2e}

\subsection{Subspace Selection and Convergence Check} \label{subsec:schur_selection_conv_check}

In sBJD, either sRR or sHRR is applied to a sketch-orthonormal basis.
As explained in \cref{subsec:srr_shrr}, both procedures return an orthogonal
factor $\Z$ and a partially reordered quasi-triangular Schur factor~$\T$.
The updated basis $\X\Z$ remains sketch-orthonormal, since
$(\skmat\X\Z)\trans(\skmat\X\Z)=\Z\trans\Z=\I$.

The sRR and sHRR procedures in \cref{alg:sRR,alg:sHRR} move the Schur blocks
associated with the $\nex$ leftmost eigenvalues to the leading positions,
ordering them by increasing real part.
The reordering preserves complete $2 \times 2$ blocks and imposes no ordering
on the remaining blocks.
When selecting subspaces, we also preserve complete Schur blocks by using the
method in~\cite[sect.~4.1]{lili26}.
To approximate the target invariant subspace, we select the first $\mynev$
columns of $\X$ to form $\Xev$, where $\mynev = \nev + 1$ if truncating at $\nev$ would split
a $2 \times 2$ Schur block, and $\mynev = \nev$ otherwise.
The same rule is applied to $\nex$ when restarting, to determine the number~$\mynex$ of columns of $\X$ to retain.

To assess the accuracy of the selected approximate invariant subspace, we
monitor the convergence of BJD and sBJD using the relative residual norms
$\resnorm$ and $\skresnorm$, respectively, which are defined as
\begin{equation}
  \label{eq:sketched-convergence-check}
  \resnorm =
  \frac{\norm{\Rev}_{\fro}}
  {\norm{\Xev}_{\fro}
    \bigl(\norm{\A}_{2} + \norm{\Thev}_{2}\bigr)},
  \qquad
  \skresnorm =
  \frac{\norm{\skRev}_{\fro}}
  {\norm{\skXev}_{\fro}
    \bigl(\norm{\A}_{2} + \norm{\Tev}_{2}\bigr)},
\end{equation}
where $\Rev$ is defined in~\eqref{eq:bjd_residual_projection} and $\skRev =
\skmat \A \Xev - \skmat \Xev \Tev$.

\subsection{Correction Equations} \label{subsec:decoupled_corr}

If in~\eqref{eq:bjd_corr_matrix} we replace $\JDproj$ by the sketched projector
\begin{equation*}
\sJDproj = \I_{\szA} - \Xev (\skmat \Xev)\trans \skmat,
\end{equation*}
and $\Thev$ by $\Tev$, we obtain the sBJD correction equations
\begin{equation}\label{eq:sbjd_corr_matrix}
\sJDproj \A \JDW - \sJDproj \JDW \Tev = -\sJDproj \Rev,
\qquad
\sJDproj \JDW = \JDW,
\qquad
\Rev = \A \Xev - \Xev \Tev,
\end{equation}
which can be solved entirely in real arithmetic.
A similar correction equation based on sketched orthogonality was considered
by Grigori, Park, and Simunec~\cite{gps26}.

The nonzero off-diagonal blocks of $\Tev$ in~\eqref{eq:sbjd_corr_matrix} couple
the correction equations associated with distinct Schur blocks.
We decouple these equations by retaining only the diagonal blocks of $\Tev$ in
the term $\sJDproj \JDW \Tev$ and considering the full $\Tev$ only in the
computation of the residual $\Rev$.
A similar block decoupling strategy was used
in the literature~\cite{rtka15,
  fsv98, varo07}.

Let $\ind_{1}, \ldots, \ind_{\sJDnumblock}$ be the index sets of the
$\sJDnumblock$ diagonal Schur blocks of $\Tev$, and let $\T_{j, j} =
\Tev(\ind_{j}, \ind_{j})$, $\JDW_{j} = \JDW(:, \ind_{j})$, and $\R_{j} = \Rev(:,
\ind_{j})$.
The decoupled correction equations are
\begin{equation}\label{eq:sbjd_corr_decoupled}
  \sJDproj \A \JDW_{j} - \sJDproj \JDW_{j} \T_{j, j}
  = -\sJDproj \R_{j},
  \qquad
  \sJDproj \JDW_{j} = \JDW_{j},
  \qquad
  j = 1, \ldots, \sJDnumblock.
\end{equation}
Each $\T_{j, j}$ has order $1$ or $2$, and the $\sJDnumblock$ equations
in~\eqref{eq:sbjd_corr_decoupled} can be solved independently in parallel.
The right-hand sides of the correction equations can be formed directly from $\AXev = \A \Xev$.
Using $\sJDproj \Xev = \zeromat$, we have
\begin{equation}
  \label{eq:orth-fev}
  \sJDproj \Rev
  = \sJDproj(\A \Xev - \Xev \Tev)
  = \sJDproj \AXev.
\end{equation}
Using~\eqref{eq:orth-fev} and monitoring the sketched residual $\skRev$
as in \eqref{eq:sketched-convergence-check}, we can avoid forming~$\Rev$.
In fact, using $\sJDproj \R_{j} = \sJDproj \AX_{j}$ and
$\sJDproj \JDW_{j} = \JDW_{j}$, we can rewrite~\eqref{eq:sbjd_corr_decoupled} as
\begin{equation}\label{eq:sbjd_corr_decoupled_impl}
  (\sJDproj \A) \JDW_{j} - \JDW_{j} \T_{j,j}
  = -\sJDproj \AX_{j},
  \qquad
  \sJDproj \JDW_{j} = \JDW_{j},
  \qquad
  j = 1, \ldots, \sJDnumblock,
\end{equation}
where $\AX_{j} = \AXev(:, \ind_{j})$.
We approximately solve the decoupled correction
equations~\eqref{eq:sbjd_corr_decoupled_impl} using a Krylov subspace
method with a zero initial guess.
Since the right-hand sides lie in $\Span\{\sJDproj\}$ and the Krylov subspaces
are generated by $\sJDproj \A$, the Krylov approximations satisfy the
constraint in exact arithmetic.

If $\T_{j,j}$ has order one, then equation~\eqref{eq:sbjd_corr_decoupled_impl}
reduces to a shifted linear system for a single correction vector, which we
solve inexactly using $k$ iterations of GMRES~\cite{saad03}.

If $\T_{j,j}$ has order two, then equation~\eqref{eq:sbjd_corr_decoupled_impl}
is a Sylvester equation with a large left coefficient $\sJDproj \A$ and a small
right coefficient $\T_{j,j}$.
We use a one-sided Krylov subspace method~\cite[sect.~4.3]{simo16} to
reduce the dimension of the large coefficient.
Specifically, we apply a $\sylkrydim$-step block Arnoldi process to $\sJDproj
\A$ with the starting block $-\sJDproj \AX_{j} \in \bbR^{\szA \times 2}$, which
yields an orthonormal basis $\sylbasis_{2 \sylkrydim} \in \bbR^{\szA \times 2
  \sylkrydim}$ and the projected block upper Hessenberg matrix $\H_{2
  \sylkrydim} = \sylbasis_{2 \sylkrydim}\trans (\sJDproj \A) \sylbasis_{2
  \sylkrydim}$.

We approximate the correction block by
$\sylbasis_{2\sylkrydim}\sylcoeff_{2\sylkrydim}$, where the coefficient matrix~$\sylcoeff_{2\sylkrydim}$ is determined by requiring the Sylvester residual to
be orthogonal to $\Span\{\sylbasis_{2\sylkrydim}\}$.
This Galerkin condition yields the reduced Sylvester equation
\begin{equation*}
\H_{2\sylkrydim}\sylcoeff_{2\sylkrydim}
-\sylcoeff_{2\sylkrydim}\T_{j,j}
=\sylfirst\sylbeta,
\end{equation*}
where $\sylfirst=[\I_2,\zeromat,\ldots,\zeromat]\trans
\in\bbR^{2\sylkrydim\times 2}$ and $\sylbeta\in\bbR^{2\times 2}$ is the upper
triangular factor in the thin QR factorization of $-\sJDproj\AX_j$, the starting
block of the Arnoldi process.
The resulting small, dense Sylvester equation can be solved using a direct
method such as the Bartels--Stewart algorithm~\cite{bast72}.

\subsection{Basis Expansion and Sketch Updates} \label{subsec:maintain_sketches}

As in~\cite[sect.~4.3]{lili26}, in \cref{alg:sBJD_blkdiag} we maintain
$\skX = \skmat \X$ and $\skAX = \skmat \A \X$ and compute $\AXev = \A \Xev$ when
needed.
When restarting, we truncate the basis and its
sketches on \cref{step:sBJD_blkdiag_restart}.

For the correction block $\JDW$, we compute
\begin{equation*}
  \sJDskW = \skmat \JDW,
  \qquad
  \H = \skX\trans \sJDskW,
  \qquad
  \sJDskW - \skX \H = \sJDskWnew \whiteingR,
\end{equation*}
where the last equality is a thin QR factorization, assuming that the projected
sketch has full column rank.
The corresponding whitened correction block is $\JDWnew = (\JDW - \X
\H)\whiteingR^{-1}$, but we never need to form it explicitly.
On \cref{step:sBJD_blkdiag_expand}, we append to $\skX$ and $\skAX$ the
sketches $\skmat \JDWnew$ and $\skmat \A \JDWnew$, which we form as
\begin{equation*}
  \skmat \JDWnew = \sJDskWnew,
  \qquad
  \skmat \A \JDWnew
  = (\skmat \A \JDW - \skAX \H)\whiteingR^{-1}.
\end{equation*}
After extraction, both sketches are multiplied by $\Z$ to remain consistent with
the updated basis $[\X,\JDWnew]\Z$.
To compute this full-dimensional basis without explicitly forming $\JDWnew$, we
combine the projection, whitening, and sRR or sHRR transformation into a single
update on \cref{step:sBJD_blkdiag_basis_update}.

Substituting the definition of $\JDWnew$ and collecting terms, we can express
the transformed basis directly in terms of $\X$ and $\JDW$, since
\begin{equation*}
[\X,\JDWnew]\Z
= \X\C_{\X} + \JDW\C_{\JDW},
\end{equation*}
where $\C_{\X}$ and $\C_{\JDW}$ are computed on
\cref{step:sBJD_blkdiag_CX_CW} by partitioning $\Z$.
Thus, the updated basis is formed directly from $\X$ and $\JDW$, without
explicitly computing $\JDWnew$.

%% file: convergence.tex
\section{Convergence Analysis} \label{sec:convergence}

Now we analyze local convergence of sBJD with sRR extraction.

We begin by introducing some notation used throughout this section.
Let $0 < \lam_{1} \leq \cdots \leq \lam_{\szA}$ be the eigenvalues of the SPD
matrix $\A$ in~\eqref{eq:evp}, and let $\V_{1}$ and $\V_{2}$ contain orthonormal
eigenvectors associated with
\begin{equation*}
  \Lam_{1} = \diag\{\lam_{1}, \ldots, \lam_{\nev}\}
  \quad\text{and}\quad
  \Lam_{2} = \diag\{\lam_{\nev+1}, \ldots, \lam_{\szA}\},
\end{equation*}
respectively.
We define
\begin{equation*}
  \subspaceV_{1} = \Span\{\V_{1}\},
  \qquad
  \evgap = \lam_{\nev+1} - \lam_{\nev} > 0,
  \qquad
  \evwidth = \lam_{\szA} - \lam_{1},
  \qquad
  \specmid=\frac{\lam_{1}+\lam_{\szA}}{2}.
\end{equation*}
Let $\X\in\bbR^{\szA\times\subspacedim}$, with $\nev < \subspacedim \ll \szA$,
be the sketch-orthonormal search basis after the sRR basis update, and let $\T$
be the corresponding partially reordered real Schur matrix.
Thus $(\skmat\X)\trans (\skmat\X) = \I_{\subspacedim}$ and $(\skmat\X)\trans
(\skmat\A\X)=\T$.
To measure how well a search subspace $\subspaceU_{\search}$ approximates a
target subspace $\subspaceU_{\target}$, we define the ``directed distance''
$\dist(\subspaceU_{\search}, \subspaceU_{\target})
= \norm{(\I_{\szA} - \P_{\search})\U_{\target}}_{2}$,
where $\P_{\search}$ is the orthogonal projector onto $\subspaceU_{\search}$
and $\U_{\target}$ is an orthonormal basis for $\subspaceU_{\target}$.
In the analysis, we use $\searcherr = \dist(\subspaceX, \subspaceV_{1})$ and
$\selectederr = \dist(\subspaceXev, \subspaceV_{1})$, where
$\subspaceX = \Span\{\X\}$ and $\subspaceXev = \Span\{\Xev\}$.
Finally, we define the shorthand notation $\skspnorm = \norm{\skmat}_{2}$.

Next, we make a number of assumptions.
First, we assume exact arithmetic and exact solution of the correction
equations.
We also assume that the projected correction sketch used in each search-space
expansion has full column rank, so that basis whitening is well defined.
At each extraction before convergence, we assume that the selected complete
Schur blocks have total order $\nev$, so $\mynev=\nev$.

We make two additional assumptions, following the analysis of the randomized
JD method by Grigori, Park, and Simunec~\cite[sects.~2 and~4]{gps26}.

\begin{assumption}[Subspace embedding]
  \label{assump:joint_embedding}
  The fixed sketching matrix $\skmat$ is a subspace embedding for
  $\Span\{\X,\A\X\}$, so that it satisfies~\eqref{eq:subspace_embedding} with
  the same distortion parameter $0 < \skeps < 1$ for all iterations.
  Sketch-orthonormality then implies
\begin{equation*}
  \frac{1}{\skupper}
  \leq \sv_{\min}(\X)
  \leq \sv_{\max}(\X)
  \leq \frac{1}{\sklower},
  \qquad
  \sklower = \sqrt{1 - \skeps},
  \qquad
  \skupper = \sqrt{1 + \skeps}.
\end{equation*}
These bounds also hold for $\Xev$.
\end{assumption}

For square matrices $\M_{1}$ and $\M_{2}$, we define their separation in the
spectral norm by $\sep_{2}(\M_{1},\M_{2}) = \min_{\norm{\Z}_{2}=1}\norm{\M_{1}\Z-\Z\M_{2}}_{2}$.

\begin{assumption}[Uniform separation]
\label{assump:selected_extraction}
Partition $\X$ and $\T$ as
\begin{equation*}
  \X =
  \begin{bmatrix}
    \Xev & \Xother
  \end{bmatrix}
  \qquad
  \T =
  \begin{bmatrix}
    \Tev & \Tevother \\
    \zeromat & \Tother
  \end{bmatrix},
  \qquad
  \Xev \in \bbR^{\szA \times \nev}.
\end{equation*}
Then, $\sep_{2}(\Tother, \Lam_{1}) \geq \sepbound$ for a constant $\sepbound >
0$ independent of the iteration.
\end{assumption}

We first establish a relation between $\searcherr$ and $\selectederr$.

\begin{lemma}[Relation between subspace distances]
  \label{lem:selectederr_searcherr_relation}
  Under \cref{assump:joint_embedding,assump:selected_extraction}, we have
  \begin{equation*}
    \searcherr \leq \selectederr
    \leq \srrfactor\searcherr,\qquad
    \srrfactor = \left(1 + \frac{\skupper^{2}\evwidth^{2}}
      {\sklower^{2}\sepbound^{2}}\right)^{\frac{1}{2}}.
\end{equation*}
\end{lemma}

\begin{proof}
The lower bound follows from $\subspaceXev\subseteq\subspaceX$.
If we decompose $\V_{1}$ as
\begin{equation*}
  \V_{1}
  =
  \X\CXVone
  +
  \errVoneX,
  \qquad
  \CXVone = \X\pinv \V_{1}
  =
  \begin{bmatrix}
    \CXVone_{\ev} \\
    \CXVone_{\other}
  \end{bmatrix},
  \qquad
  \errVoneX
  =
  (\I_{\szA}-\X \X\pinv)\V_{1},
\end{equation*}
where $\X^{\dagger}$ denotes the Moore--Penrose pseudoinverse of $\X$,
then $\X\trans\errVoneX=\zeromat$ and $\norm{\errVoneX}_{2}=\searcherr$.
Multiplying $\A\V_{1}=\V_{1}\Lam_{1}$ by $(\skmat\X)\trans\skmat$ and taking
the lower block gives
\begin{equation*}
\Tother \CXVone_{\other} - \CXVone_{\other} \Lam_{1}
=
(\skmat\Xother)\trans (\skmat \resXCVoneX),
\end{equation*}
where
$\resXCVoneX = \errVoneX \Lam_{1} - \A \errVoneX
= \A\X \CXVone -\X \CXVone \Lam_{1}$.
Its columns lie in $\Span\{\X,\A\X\}$; thus
\begin{equation*}
\norm{\skmat \resXCVoneX}_{2}
\leq
\skupper\norm{\resXCVoneX}_{2}
\leq
\skupper
\bigl(
\norm{\Lam_{1}-\specmid\I_{\nev}}_{2}
+\norm{\A-\specmid\I_{\szA}}_{2}
\bigr)\searcherr
\leq
\skupper\evwidth\searcherr.
\end{equation*}
Since $\norm{\skmat\Xother}_{2}=1$, the definition of $\sep_{2}$
and \cref{assump:selected_extraction} imply
\begin{equation*}
\norm{\CXVone_{\other}}_{2}
\leq
\frac{\norm{\skmat\Xother}_{2} \norm{\skmat \resXCVoneX}_{2}}{\sepbound}
\leq
\frac{\skupper\evwidth\searcherr}{\sepbound}.
\end{equation*}
Finally, we obtain
\begin{equation*}
\begin{aligned}
\selectederr^{2}
&=
\norm{(\I_{\szA}-\Xev \Xev\pinv)\V_{1}}_{2}^{2}
\leq
\norm{\V_{1}-\Xev \CXVone_{\ev}}_{2}^{2}\\
&=
\norm{\Xother \CXVone_{\other} + \errVoneX}_{2}^{2}
\leq
\searcherr^{2}
+
\frac{\norm{\CXVone_{\other}}_{2}^{2}}{\sklower^{2}}
\leq\srrfactor^{2}\searcherr^{2},
\end{aligned}
\end{equation*}
where the first inequality follows from the optimality of orthogonal projection,
the second equality from
$\V_{1}
=\Xev\CXVone_{\ev} + \Xother\CXVone_{\other}+\errVoneX$,
and the second inequality from
$\Xother\trans\errVoneX=\zeromat$
and $\norm{\Xother}_{2}\leq1/\sklower$.
\end{proof}

Write $\Xev=\V_{1}\CVoneXev+\V_{2}\CVtwoXev$,
where $\CVoneXev=\V_{1}\trans\Xev$
and $\CVtwoXev=\V_{2}\trans\Xev$.
If $\selectederr<1$, then $\CVoneXev$ is nonsingular, and we can apply the
basis transformations
\begin{equation*}
\begin{gathered}
\trXev
=\Xev \CVoneXev^{-1}
=\V_{1}+\V_{2}\CVtwotrXev,
\qquad
\trsJDW=\JDW \CVoneXev^{-1},
\qquad
\trRev
=\Rev \CVoneXev^{-1},
\\
\trTev
=\CVoneXev \Tev \CVoneXev^{-1}
=(\skmat\trXev)\pinv (\skmat\A\trXev),
\end{gathered}
\end{equation*}
where $\CVtwotrXev = \CVtwoXev \CVoneXev^{-1}$.
The transformed residual satisfies $\trRev = \A \trXev - \trXev \trTev$, and
this change of basis leaves the sketched projector unchanged, since
\begin{equation*}
\sJDproj
=\I_{\szA} - \Xev (\skmat\Xev)\trans \skmat
=\I_{\szA}  - \trXev (\skmat\trXev)\pinv \skmat.
\end{equation*}
Since the sRR orthogonality condition gives
$\sJDproj\trRev=\trRev$,
the coupled correction equations~\eqref{eq:sbjd_corr_matrix}
are equivalent to
\begin{equation}\label{eq:transformed_coupled_correction_equation}
\sJDproj\A\trsJDW-\trsJDW\trTev=-\trRev,
\qquad
\sJDproj\trsJDW=\trsJDW.
\end{equation}
The next lemma expresses the norm of $\CVtwotrXev$ in terms of $\selectederr$.

\begin{lemma}
\label{lem:norm_transCoeffevtwo_selectederr}
If $\selectederr < 1$, then
$\normtransCoeffevtwo = \norm{\CVtwotrXev}_{2} = \selectederr / \sqrt{1 - \selectederr^{2}}$.
\end{lemma}

\begin{proof}
Since $\trXev\trans\trXev
=\I_{\nev}+\CVtwotrXev\trans\CVtwotrXev$,
the orthogonal projector onto $\subspaceXev$ is
$\P_{\subspaceXev}
=\trXev(\I_{\nev}+\CVtwotrXev\trans\CVtwotrXev)^{-1}
\trXev\trans$.
Using $\V_{1}\trans\trXev=\I_{\nev}$
and the definition of $\selectederr$, we obtain
\begin{equation*}
\selectederr^{2}
=\norm{\V_{1}\trans
(\I_{\szA}-\P_{\subspaceXev})\V_{1}}_{2}
=\norm{\I_{\nev}
-(\I_{\nev}+\CVtwotrXev\trans\CVtwotrXev)^{-1}}_{2}
=\frac{\normtransCoeffevtwo^{2}}
{1+\normtransCoeffevtwo^{2}}.
\end{equation*}
Rearranging gives the desired result.
\end{proof}

\subsection{Quadratic Convergence of the Coupled sBJD Algorithm}
\label{subsec:sBJD_coupled_quadratic}

The next lemma estimates the distance between $\trTev$ and $\Lam_{1}$.

\begin{lemma}[Error of the transformed projected matrix]
\label{lem:error_tr_proj_mat}
Under \cref{assump:joint_embedding},
if $\selectederr < 1$,
then $\skmat \trXev$ has full column rank and
\begin{equation*}
\norm{\trTev - \Lam_{1}}_{2}
\leq
\frac{\skspnorm\evwidth}{\sklower} \normtransCoeffevtwo
=\bigO(\selectederr).
\end{equation*}
\end{lemma}

\begin{proof}
  By the subspace embedding assumption, for any vector $\Mat{z} \in \bbR^{\nev}$
  we have
\begin{equation*}
  \|\skmat\trXev \Mat{z}\|_{2}^{2}
  \geq
  \sklower^{2}\|\trXev \Mat{z}\|_{2}^{2}
  =
  \sklower^{2}\Mat{z}\trans(\I_{\nev}+\CVtwotrXev\trans\CVtwotrXev)\Mat{z}
  \geq
  \sklower^{2}\|\Mat{z}\|_{2}^{2}.
\end{equation*}
Therefore, $\sv_{\min}(\skmat\trXev)\geq\sklower$ and
\begin{equation}\label{eq:norm_sktrXev_sk}
\norm{(\skmat\trXev)\pinv\skmat}_{2}
\leq
\frac{\skspnorm}{\sklower}.
\end{equation}
Shifting $\Lam_{1}$ and $\Lam_{2}$ by $\specmid$ gives
\begin{equation}\label{eq:norm_Lam2_CVtwotrXev_minus_CVtwotrXev_Lam1}
\norm{\Lam_{2}\CVtwotrXev-\CVtwotrXev\Lam_{1}}_{2}
\leq
\evwidth \normtransCoeffevtwo.
\end{equation}
Combining~\eqref{eq:norm_sktrXev_sk}
and~\eqref{eq:norm_Lam2_CVtwotrXev_minus_CVtwotrXev_Lam1},
we have
\begin{equation*}
\begin{aligned}
\norm{\trTev-\Lam_{1}}_{2}
&=\norm{(\skmat\trXev)\pinv\skmat
        (\A\trXev-\trXev\Lam_{1})}_{2}\\
&=\norm{(\skmat\trXev)\pinv\skmat\V_{2}
        (\Lam_{2}\CVtwotrXev-\CVtwotrXev\Lam_{1})}_{2}
\leq\frac{\skspnorm\evwidth}{\sklower} \normtransCoeffevtwo.
\end{aligned}
\end{equation*}
The  $\bigO(\selectederr)$ bound follows from \cref{lem:norm_transCoeffevtwo_selectederr}.
\end{proof}

Next, we show that the expanded search space after the coupled correction
contains a candidate subspace whose distance to $\subspaceV_{1}$ is
$\bigO(\selectederr^{2})$.

\begin{lemma}[Quadratic accuracy of the coupled candidate subspace]
\label{lem:quad_acc_coupled_candidate_subspace}
Let $\localradius$ be such that
\begin{equation}\label{eq:coupled_local_radius}
0 \leq \selectederr \leq \localradius <
\frac{\sklower\evgap}
{\sqrt{\sklower^{2}\evgap^{2}
+4\skspnorm^{2}\evwidth^{2}}},
\end{equation}
and let
\begin{equation*}
\localdenom
=\sklower\sqrt{1-\localradius^{2}}
\bigl(\sklower\evgap\sqrt{1-\localradius^{2}}
-\skspnorm\evwidth\localradius\bigr)
\bigl(\sklower\evgap\sqrt{1-\localradius^{2}}
-2\skspnorm\evwidth\localradius\bigr)>0.
\end{equation*}
Under \cref{assump:joint_embedding},
equation~\eqref{eq:sbjd_corr_matrix} has a unique constrained solution $\JDW$.
The candidate basis $\Y=\Xev+\JDW$ satisfies $\rank(\skmat\Y)=\nev$ and
\begin{equation*}
\dist(\Span\{\Y\},\subspaceV_{1})
\leq
\frac{\skspnorm^{2}\evwidth^{2}
\bigl(\sklower\sqrt{1-\localradius^{2}}
+\skspnorm\localradius\bigr)}
{\localdenom}
\selectederr^{2}
=\bigO(\selectederr^{2}).
\end{equation*}
\end{lemma}

To prove \cref{lem:quad_acc_coupled_candidate_subspace}, we need an
alternative formulation of the coupled correction equation.

\begin{lemma}[Sylvester formulation of the coupled correction equation]
\label{lem:coupled_corr_syl}
Suppose that \cref{assump:joint_embedding} holds and that $\selectederr<1$.
Set $\CsktrXevskVtwo = (\skmat\trXev)\pinv(\skmat\V_{2})$.
The substitution $\trsJDW = \sJDproj\V_{2} \trsylcorrC$
transforms the constrained system~\eqref{eq:transformed_coupled_correction_equation}
into the equivalent Sylvester equation
\begin{equation}\label{eq:coupled_reduced_correction}
\sylcorleftmat
\trsylcorrC-\trsylcorrC\trTev
=-\sylcorrrhs,
\end{equation}
where $\sylcorleftmat = \Lam_{2} -\sylcorrrhs \CsktrXevskVtwo$
and $\sylcorrrhs = \Lam_{2}\CVtwotrXev-\CVtwotrXev\Lam_{1}$.
If, in addition,
\begin{equation}
\label{eq:domK}
\domK=\evgap
-\frac{2\skspnorm\evwidth}{\sklower}\normtransCoeffevtwo>0,
\end{equation}
then~\eqref{eq:coupled_reduced_correction} has a unique solution $\trsylcorrC$ satisfying
$\norm{\trsylcorrC}_{2} \leq \evwidth\normtransCoeffevtwo/\domK$.
\end{lemma}

\begin{proof}
Using $\trXev=\V_{1}+\V_{2}\CVtwotrXev$,
$\trRev = \sJDproj \A \trXev$,
and $\sJDproj \trXev = \zeromat$, we have
\begin{equation}
\label{eq:coupled_projection_identities}
\trRev
=\sJDproj\V_{2}\sylcorrrhs,
\qquad
\sJDproj\A\sJDproj\V_{2}
=\sJDproj\V_{2}\sylcorleftmat.
\end{equation}
Moreover,
\begin{equation*}
\begin{aligned}
(\V_{2}\trans-\CVtwotrXev\V_{1}\trans)\sJDproj\V_{2}
& =
(\V_{2}\trans-\CVtwotrXev\V_{1}\trans) (\V_{2} - \trXev \CsktrXevskVtwo) \\
& =(\V_{2}\trans-\CVtwotrXev\V_{1}\trans)\V_{2}
=\I_{\szA-\nev}.
\end{aligned}
\end{equation*}
The second equality uses
$(\V_{2}\trans-\CVtwotrXev\V_{1}\trans)\trXev=\zeromat$.
Thus $\sJDproj\V_{2}$ has full column rank.
Since $\rank(\sJDproj)=\szA-\nev$,
$\Span\{\sJDproj\V_{2}\} = \Span\{\sJDproj\}$.
Every constrained correction therefore has a unique representation
$\trsJDW=\sJDproj\V_{2}\trsylcorrC$.
Substituting this representation into~\eqref{eq:transformed_coupled_correction_equation}
and using~\eqref{eq:coupled_projection_identities}
gives~\eqref{eq:coupled_reduced_correction}.

Assume now that~\eqref{eq:domK} holds.
Since $\sep_{2}(\Lam_{2},\Lam_{1})=\evgap$,~\eqref{eq:norm_Lam2_CVtwotrXev_minus_CVtwotrXev_Lam1}
and \cref{lem:error_tr_proj_mat} give
\begin{equation*}
\sep_{2}(\sylcorleftmat,\trTev)
\geq
\sep_{2}(\Lam_{2}, \Lam_{1})
-\norm{\sylcorrrhs}_{2}
 \norm{\CsktrXevskVtwo}_{2}
-\norm{\trTev-\Lam_{1}}_{2}
\geq
\domK>0,
\end{equation*}
where the second inequality uses~\eqref{eq:norm_sktrXev_sk} to bound
\begin{equation} \label{eq:norm_CsktrXevskVtwo}
\norm{\CsktrXevskVtwo}_{2} \leq \norm{(\skmat\trXev)\pinv\skmat}_{2}
\leq \frac{\skspnorm}{\sklower}.
\end{equation}
Hence~\eqref{eq:coupled_reduced_correction}
has a unique solution $\trsylcorrC$.
Using~\eqref{eq:norm_Lam2_CVtwotrXev_minus_CVtwotrXev_Lam1},
\begin{equation*}
\domK\norm{\trsylcorrC}_{2}
\leq
\norm{\sylcorleftmat\trsylcorrC-\trsylcorrC\trTev}_{2}
=
\norm{\sylcorrrhs}_{2}
\leq
\evwidth\normtransCoeffevtwo.
\end{equation*}
This completes the proof.
\end{proof}

\begin{proof}[Proof of \cref{lem:quad_acc_coupled_candidate_subspace}]
It can be verified that~\eqref{eq:coupled_local_radius} implies~\eqref{eq:domK}.
\Cref{lem:coupled_corr_syl} therefore gives a unique
constrained correction
$\trsJDW=\sJDproj\V_{2}\trsylcorrC$.
Set
$\trY=\Y \CVoneXev^{-1} =\trXev+\trsJDW$.
Rearranging~\eqref{eq:transformed_coupled_correction_equation} gives
\begin{equation*}
\A\trY-\trY\trTev
=\trXev(\skmat\trXev)\pinv (\skmat\A\trsJDW).
\end{equation*}

The projector identity
$\sJDproj=\I_{\szA}
-\trXev(\skmat\trXev)\pinv\skmat$
implies $(\skmat\trXev)\pinv\skmat\sJDproj=\zeromat$.
Using the correction constraint, we obtain
\begin{equation*}
(\skmat\trXev)\pinv\skmat\trY
=(\skmat\trXev)\pinv\skmat
 (\trXev+\sJDproj\trsJDW)
=\I_{\nev}.
\end{equation*}
Thus $\rank(\skmat\Y)=\nev$, and
\eqref{eq:norm_sktrXev_sk} gives
$\sv_{\min}(\trY)\geq\sklower/\skspnorm$.

Let $\CVtwotrY=\V_{2}\trans\trY$.
Since the two subspaces have the same dimension,
\begin{equation*}
\dist(\Span\{\Y\},\subspaceV_{1})
=\norm{(\V_{2}\V_{2}\trans) \bigl(\trY (\trY\trans \trY)^{-1 / 2}\bigr)}_{2}
=\norm{\CVtwotrY (\trY\trans \trY)^{-1 / 2}}_{2}
\leq
\frac{\skspnorm}{\sklower}\norm{\CVtwotrY}_{2}.
\end{equation*}

Premultiplying the equation for $\trY$ by
$\V_{2}\trans$ gives
\begin{equation*}
\Lam_{2}\CVtwotrY-\CVtwotrY\trTev
=\CVtwotrXev(\skmat\trXev)\pinv (\skmat\A\trsJDW).
\end{equation*}
By \cref{lem:error_tr_proj_mat} and~\eqref{eq:domK},
$\sep_{2}(\Lam_{2},\trTev)
\geq\evgap-\norm{\trTev-\Lam_{1}}_{2}>0$.
Hence
\begin{equation*}
\norm{\CVtwotrY}_{2}
\leq
\frac{\normtransCoeffevtwo \norm{(\skmat\trXev)\pinv\skmat\A\trsJDW}_{2}}{\evgap-\norm{\trTev-\Lam_{1}}_{2}}
\leq
\frac{\sklower \normtransCoeffevtwo}{\sklower \evgap - \skspnorm\evwidth \normtransCoeffevtwo} \norm{(\skmat\trXev)\pinv\skmat\A\trsJDW}_{2}.
\end{equation*}
It remains to estimate
$\norm{(\skmat\trXev)\pinv\skmat\A\trsJDW}_{2}$.

Since $\sJDproj\V_{2}=\V_{2}-\trXev\CsktrXevskVtwo$,
where $\CsktrXevskVtwo$ is defined in \cref{lem:coupled_corr_syl}, we have
\begin{equation*}
(\skmat\trXev)\pinv\skmat\A\sJDproj\V_{2}
=\CsktrXevskVtwo\Lam_{2}-\trTev\CsktrXevskVtwo.
\end{equation*}
Therefore, by~\eqref{eq:norm_CsktrXevskVtwo} and \cref{lem:error_tr_proj_mat},
\begin{equation*}
\begin{aligned}
\norm{(\skmat\trXev)\pinv\skmat\A\sJDproj\V_{2}}_{2}
& \leq
\norm{\CsktrXevskVtwo (\Lam_{2} - \specmid \I_{\szA - \nev}) - (\Lam_{1} - \specmid \I_{\nev})\CsktrXevskVtwo}_{2}
\\
& \quad + \norm{(\Lam_{1} - \trTev) \CsktrXevskVtwo}_{2}
\\
& \leq
\frac{\skspnorm \evwidth}{\sklower} + \frac{\skspnorm^{2} \evwidth}{\sklower^{2}} \normtransCoeffevtwo
= \frac{\skspnorm \evwidth (\sklower + \skspnorm \normtransCoeffevtwo)}{\sklower^{2}}.
\end{aligned}
\end{equation*}
Together with
$\trsJDW=\sJDproj\V_{2}\trsylcorrC$
and \cref{lem:coupled_corr_syl},
this yields
\begin{equation*}
\norm{(\skmat\trXev)\pinv\skmat\A\trsJDW}_{2}
\leq
\norm{(\skmat\trXev)\pinv\skmat\A\sJDproj\V_{2}}_{2}
\norm{\trsylcorrC}_{2}
\leq
\frac{\skspnorm\evwidth^{2}(\sklower+\skspnorm\normtransCoeffevtwo)\normtransCoeffevtwo}
     {\sklower(\sklower\evgap-2\skspnorm\evwidth\normtransCoeffevtwo)}.
   \end{equation*}
  By combining the preceding estimates with the subspace distance bound above,
  and by using
  $\normtransCoeffevtwo^{2}\leq\selectederr^{2}/(1-\localradius^{2})$ and
  $\normtransCoeffevtwo\leq\localradius/\sqrt{1-\localradius^{2}}$, we obtain
  the claimed bound.
\end{proof}

Combining the above results gives the convergence theorem for coupled sBJD.

\begin{theorem}[Local quadratic convergence of coupled sBJD]
\label{thm:coupled_sjd_quadratic}
Suppose that \cref{assump:joint_embedding,assump:selected_extraction}
hold for coupled sBJD based on~\eqref{eq:sbjd_corr_matrix}.
Let $\localradius>0$ satisfy the upper bound
in~\eqref{eq:coupled_local_radius},
and let $\localdenom$ be as defined
in \cref{lem:quad_acc_coupled_candidate_subspace}.
Define
\begin{equation*}
\constcoupledquad
=\frac{\srrfactor\skspnorm^{2}\evwidth^{2}
      \bigl(\sklower\sqrt{1-\localradius^{2}}
            +\skspnorm\localradius\bigr)}
     {\localdenom}.
\end{equation*}
If $2\constcoupledquad\localradius\leq1$
and $\selectederr\iterind{0}\leq\localradius$,
then, at each iteration before termination,
\begin{equation*}
\selectederr\iterind{\iteridx+1}
\leq\constcoupledquad(\selectederr\iterind{\iteridx})^{2}
\leq\frac{1}{2}\selectederr\iterind{\iteridx}.
\end{equation*}
Thus the selected subspaces converge locally at least quadratically.
\end{theorem}

\begin{proof}
We proceed by induction from
$\selectederr\iterind{0}\leq\localradius$.
If $\selectederr\iterind{\iteridx}\leq\localradius$,
the expanded search space contains
$\Span\{\Y\iterind{\iteridx}\}$.
\Cref{lem:selectederr_searcherr_relation,lem:quad_acc_coupled_candidate_subspace}
therefore give
\begin{equation*}
\selectederr\iterind{\iteridx+1}
\leq\srrfactor\searcherr\iterind{\iteridx+1}
\leq\srrfactor
     \dist(\Span\{\Y\iterind{\iteridx}\},\subspaceV_{1})
\leq\constcoupledquad(\selectederr\iterind{\iteridx})^{2}
\leq\frac{1}{2}\selectederr\iterind{\iteridx}.
\end{equation*}
Thus $\selectederr\iterind{\iteridx+1}\leq\localradius$,
completing the induction.
Finally, $\localradius\constcoupledquad\to0$ as $\localradius\to0$,
so the required condition holds for sufficiently small $\localradius>0$.
This completes the proof.
\end{proof}

\subsection{Linear Convergence of the Decoupled sBJD Algorithm}
\label{subsec:sBJD_decoupled_linear}

We now compare the coupled and decoupled correction equations
for the same selected sketch-orthonormal block $\Xev$.
We denote
$\Dev = \diag\{\T_{1,1},\ldots, \T_{\sJDnumblock,\sJDnumblock}\}$
throughout this section,
where $\T_{j,j}$ is the $j$th diagonal Schur block of $\Tev$.
The following lemma bounds $\norm{\Tev-\Dev}_{2}$.

\begin{lemma}[Bound on the discarded Schur couplings]
\label{lem:schur_coupling_bound}
Under \cref{assump:joint_embedding},
\begin{equation*}
\norm{\Tev-\Dev}_{2}
\leq
\offdiagbound
=\sqrt{\frac{\nev}{2}} \frac{\skeps\evwidth}{\sklower^{2}}
=\bigO(\skeps).
\end{equation*}
\end{lemma}

\begin{proof}
Since $\A$ is symmetric,
\begin{equation*}
\begin{aligned}
\Tev-\Tev\trans
& =
(\skmat\Xev)\trans (\skmat\A\Xev) - (\skmat\A\Xev)\trans (\skmat\Xev)
\\
& =
\Xev\trans(\skmat\trans\skmat-\I_{\szA})
  (\A-\specmid\I_{\szA})\Xev-\Xev\trans(\A-\specmid\I_{\szA})
  (\skmat\trans\skmat-\I_{\szA})\Xev.
\end{aligned}
\end{equation*}
The columns of $\Xev$ and
$(\A-\specmid\I_{\szA})\Xev$ lie in
$\Span\{\X,\A\X\}$.
Thus the subspace embedding assumption gives
\begin{equation*}
\norm{\Tev-\Tev\trans}_{2}
\leq2\skeps\norm{\Xev}_{2}
           \norm{(\A-\specmid\I_{\szA})\Xev}_{2}
\leq\frac{\skeps\evwidth}{\sklower^{2}}.
\end{equation*}
Since $\Dev$ retains the complete diagonal Schur blocks of $\Tev$,
\begin{equation*}
\norm{\Tev-\Dev}_{2}
\leq\norm{\Tev-\Dev}_{\fro}
\leq\frac{1}{\sqrt{2}}\norm{\Tev-\Tev\trans}_{\fro}
\leq\sqrt{\frac{\nev}{2}}\norm{\Tev-\Tev\trans}_{2}
\leq\offdiagbound.
\end{equation*}
This completes the proof.
\end{proof}

\begin{theorem}[Local correction comparison]
  \label{thm:decoupled_correction_distance}
  Suppose that \cref{assump:joint_embedding} and~\eqref{eq:coupled_local_radius}
  hold.
  In this case, let $\domK > 0$ be as in~\eqref{eq:domK}.
  Consider the coupled and decoupled correction equations with the same
  $\sJDproj$ and $\Rev$:
\begin{equation*}
\begin{aligned}
\sJDproj\A\JDWc-\JDWc\Tev
&=
-\Rev,
&\qquad
\sJDproj\JDWc
&=
\JDWc,\\
\sJDproj\A\JDWd-\JDWd\Dev
&=
-\Rev,
&\qquad
\sJDproj\JDWd
&=
\JDWd.
\end{aligned}
\end{equation*}
Both correction equations have unique constrained solutions, and
\begin{equation*}
\norm{\JDWd-\JDWc}_{2}
\leq
\frac{\sqrt{\sJDnumblock} \skupper\skspnorm\evwidth\offdiagbound}
     {\sklower^{3}(1-\selectederr^{2})\domK^{2}}
\selectederr.
\end{equation*}
For a fixed eigenvalue problem, this bound is $\bigO(\skeps\selectederr)$
as $(\skeps,\selectederr)\to(0,0)$, provided that $\skspnorm$ remains bounded.
\end{theorem}

To prove \cref{thm:decoupled_correction_distance},
we need the following lemma.
\begin{lemma}[Separation for block diagonal parts]
\label{lem:block_diagonal_separation}
For any square matrix $\M$, we have
\begin{equation*}
\sep_{2}(\M,\Dev)
\geq
\frac{\sep_{2}(\M,\Tev)}{\sqrt{\sJDnumblock}}.
\end{equation*}
\end{lemma}

\begin{proof}
It suffices to prove the result for $\sepMTev = \sep_{2}(\M,\Tev) > 0$.
In this case, $\M$ has no eigenvalue in common with any $\T_{j,j}$.
For each $j$,
consider the solution $\Z$ of $\M\Z-\Z\Tev = \sepMTevRHS$,
where only the $j$th column block of $\sepMTevRHS$, $\sepMTevRHS_{j}$, is nonzero.
Block forward substitution gives $\Z_{i} = \zeromat$ for $i < j$
and $\M \Z_{j} - \Z_{j}\T_{j,j} = \sepMTevRHS_{j}$.
Hence
\begin{equation*}
\norm{\Z_{j}}_{2}
\leq
\norm{\Z}_{2}
\leq
\frac{\norm{\sepMTevRHS_{j}}_{2}}{\sepMTev}.
\end{equation*}
Since $\sepMTevRHS_{j}$ is arbitrary,
$\sep_{2}(\M,\T_{j,j}) \geq \sepMTev$.

For arbitrary
$\Z
=
\begin{bmatrix}
\Z_1&\cdots&\Z_{\sJDnumblock}
\end{bmatrix}
$,
set $\sepMTevRHS=\M \Z-\Z\Dev$.
Applying the preceding bound blockwise gives
\begin{equation*}
\norm{\Z}_{2}^{2}
\leq
\sum_{j=1}^{\sJDnumblock}\norm{\Z_{j}}_{2}^{2}
\leq
\frac{1}{\sepMTev^{2}}
\sum_{j=1}^{\sJDnumblock}\norm{\sepMTevRHS_{j}}_{2}^{2}
\leq
\frac{\sJDnumblock}{\sepMTev^{2}}\norm{\sepMTevRHS}_{2}^{2}.
\end{equation*}
Taking the minimum over $\norm{\Z}_{2}=1$ proves the lemma.
\end{proof}

\begin{proof}[Proof of \cref{thm:decoupled_correction_distance}]
Using $\CVoneXev = \V_{1}\trans\Xev$ and the definition of $\selectederr$,
\begin{equation*}
\sv_{\min}\bigl(\CVoneXev(\Xev\trans\Xev)^{-\frac{1}{2}}\bigr)
=\sqrt{1-\selectederr^{2}}.
\end{equation*}
Together with the basis bounds in \cref{assump:joint_embedding}, we have
\begin{equation*}
\norm{\CVoneXev}_{2}
\leq
\frac{1}{\sklower},
\qquad
\norm{\CVoneXev^{-1}}_{2}
\leq
\frac{\skupper}{\sqrt{1-\selectederr^{2}}},
\qquad
\cond_{2}(\CVoneXev)
\leq
\frac{\skupper}{\sklower\sqrt{1-\selectederr^{2}}}.
\end{equation*}
As in the proof of \cref{lem:coupled_corr_syl},
we write
$\JDWc=\sJDproj\V_{2}\sylcorrCc$
and $\JDWd=\sJDproj\V_{2}\sylcorrCd$
to obtain
\begin{equation*}
\begin{aligned}
\sylcorleftmat\sylcorrCc-\sylcorrCc\Tev
&=-\sylcorrrhs\CVoneXev,\\
\sylcorleftmat\sylcorrCd-\sylcorrCd\Dev
&=-\sylcorrrhs\CVoneXev,
\end{aligned}
\end{equation*}
where $\sylcorleftmat$ and $\sylcorrrhs$ are defined in that lemma.
By \cref{lem:block_diagonal_separation}
and $\trTev=\CVoneXev\Tev\CVoneXev^{-1}$,
\begin{equation*}
\sep_{2}(\sylcorleftmat, \Dev)
\geq
\frac{\sep_{2}(\sylcorleftmat, \Tev)}{\sqrt{\sJDnumblock}}
\geq
\frac{\sep_{2}(\sylcorleftmat,\trTev)}{\sqrt{\sJDnumblock} \cond_{2}(\CVoneXev)}
\geq
\frac{\domK}{\sqrt{\sJDnumblock} \cond_{2}(\CVoneXev)}>0.
\end{equation*}
Here the second inequality uses
\cite[Chapter V, Section 2, Exercise 1]{stsu90},
and the last follows from the proof of \cref{lem:coupled_corr_syl}.
Both Sylvester equations therefore have unique solutions
$\sylcorrCc$ and $\sylcorrCd$.

Subtracting the two reduced equations gives
\begin{equation*}
\sylcorleftmat (\sylcorrCd-\sylcorrCc)
-(\sylcorrCd-\sylcorrCc)\Dev
=
-\sylcorrCc(\Tev-\Dev).
\end{equation*}
Using the above estimates, we have
\begin{equation*}
\norm{\sylcorrCd-\sylcorrCc}_{2}
\leq
\frac{\sqrt{\sJDnumblock} \skupper}{\sklower\sqrt{1-\selectederr^{2}}\domK}
\norm{\sylcorrCc}_{2}\norm{\Tev-\Dev}_{2}.
\end{equation*}
Since $\trsylcorrCc = \sylcorrCc\CVoneXev^{-1}$ satisfies~\eqref{eq:coupled_reduced_correction},
\cref{lem:coupled_corr_syl} gives
\begin{equation*}
\norm{\sylcorrCc}_{2}
\leq\norm{\trsylcorrCc}_{2}\norm{\CVoneXev}_{2}
\leq\frac{\evwidth\normtransCoeffevtwo}{\sklower\domK}.
\end{equation*}

On the other hand,
$\norm{\sJDproj\V_{2}}_{2}
\leq
\norm{\sJDproj}_{2}
=
\norm{\I_{\szA}-\sJDproj}_{2}
\leq
\skspnorm/\sklower$.
Combining these estimates with
$\JDWd-\JDWc=\sJDproj\V_{2}(\sylcorrCd-\sylcorrCc)$,
\cref{lem:schur_coupling_bound}, and
\cref{lem:norm_transCoeffevtwo_selectederr}
gives the desired bound.
\end{proof}

\begin{theorem}[Local linear convergence of decoupled sBJD]
\label{thm:decoupled_sjd_linear}
Suppose that \cref{assump:joint_embedding,assump:selected_extraction}
hold for decoupled sBJD with sRR extraction.
Let $\localradius>0$ satisfy the upper bound
in~\eqref{eq:coupled_local_radius},
and let $\constcoupledquad$ be the constant defined
in \cref{thm:coupled_sjd_quadratic} for this radius.
Define
\begin{equation*}
\constdecoupledquad
=\localradius\constcoupledquad
+\frac{\srrfactor\sqrt{\nev} \skupper\skspnorm^{2}\evwidth\offdiagbound}
{\sklower
\bigl(\sklower\evgap\sqrt{1-\localradius^{2}}
-2\skspnorm\evwidth\localradius\bigr)^{2}}.
\end{equation*}
If $\constdecoupledquad<1$
and $\selectederr\iterind{0}\leq\localradius$,
then, at each iteration before termination,
\begin{equation*}
\selectederr\iterind{\iteridx+1}
\leq\constdecoupledquad\selectederr\iterind{\iteridx}.
\end{equation*}
Thus the selected subspaces converge locally at least linearly.
Moreover, such a radius $\localradius$
with $\constdecoupledquad<1$ exists
for sufficiently small $\skeps$,
provided that $\skspnorm$ remains bounded
and $\sepbound$ remains bounded away from zero
as $\skeps\to0$.
\end{theorem}

\begin{proof}
Suppose that $\selectederr\iterind{\iteridx}\leq\localradius$,
and suppress the current iteration index.
Let $\JDWc$ and $\JDWd$ be the coupled and decoupled
corrections at the same selected block,
and set $\Yc=\Xev+\JDWc$ and $\Yd=\Xev+\JDWd$.
The correction constraints and sketch-orthonormality of $\Xev$ give
\begin{equation*}
(\skmat\Xev)\trans (\skmat\Yc)
=(\skmat\Xev)\trans (\skmat\Yd)
=\I_{\nev},
\quad
\sv_{\min}(\Yc), \sv_{\min}(\Yd) \geq \frac{1}{\skspnorm}.
\end{equation*}
Since $\Yc - \Yd = \JDWc - \JDWd$, we have
\begin{equation*}
\dist(\Span\{\Yd\},\Span\{\Yc\})
\leq
\frac{\norm{\Yd-\Yc}_{2}}{\sv_{\min}(\Yc)}
\leq\skspnorm\norm{\JDWd-\JDWc}_{2}.
\end{equation*}
The expanded search space contains $\Span\{\Yd\}$.
Since $\Span\{\Yc\}$, $\Span\{\Yd\}$, and $\subspaceV_{1}$ all have dimension
$\nev$, the subspace distance satisfies the triangle inequality.
Thus
\cref{lem:selectederr_searcherr_relation,lem:quad_acc_coupled_candidate_subspace},
together with \cref{thm:decoupled_correction_distance}, give
\begin{equation*}
\begin{aligned}
\selectederr\iterind{\iteridx+1}
&\leq
\srrfactor\searcherr\iterind{\iteridx+1}
\leq
\srrfactor\dist\bigl(
\Span\{\Yd\iterind{\iteridx}\},\subspaceV_{1}\bigr)
\\
&\leq
\srrfactor\biggl(
\dist\bigl(\Span\{\Yc\iterind{\iteridx}\},\subspaceV_{1}\bigr)
+
\dist\bigl(\Span\{\Yd\iterind{\iteridx}\},
\Span\{\Yc\iterind{\iteridx}\}\bigr)
\biggr)
\\
&\leq
\constcoupledquad(\selectederr\iterind{\iteridx})^{2}
+
\frac{\srrfactor\sqrt{\nev} \skupper\skspnorm^{2}\evwidth\offdiagbound}
{\sklower^{3}
\bigl(1-(\selectederr\iterind{\iteridx})^{2}\bigr)
(\domK\iterind{\iteridx})^{2}}
\selectederr\iterind{\iteridx}
\\
&\leq
\biggl(
\constcoupledquad\selectederr\iterind{\iteridx}
+
\frac{\srrfactor\sqrt{\nev} \skupper\skspnorm^{2}\evwidth\offdiagbound}
{\sklower
\bigl(\sklower\evgap\sqrt{1-\localradius^{2}}
-2\skspnorm\evwidth\localradius\bigr)^{2}}
\biggr)
\selectederr\iterind{\iteridx}
\\
&\leq
\constdecoupledquad\selectederr\iterind{\iteridx}.
\end{aligned}
\end{equation*}
Here we use $\sJDnumblock\leq\nev$,~\eqref{eq:domK},
\cref{lem:norm_transCoeffevtwo_selectederr},
and $\selectederr\iterind{\iteridx}\leq\localradius$.
Since $\constdecoupledquad<1$,
induction from $\selectederr\iterind{0}\leq\localradius$
establishes the stated bound at every iteration.

Finally, if
\begin{equation}
\label{eq:decoupled_linear_condition}
\lim_{\localradius\to0}\constdecoupledquad
=
\frac{\srrfactor\sqrt{\nev}\,
\skupper\skspnorm^{2}\evwidth\offdiagbound}
{\sklower^{3}\evgap^{2}}<1,
\end{equation}
then $\constdecoupledquad<1$
holds for sufficiently small $\localradius>0$.
The condition~\eqref{eq:decoupled_linear_condition} holds
if $\skeps$ is sufficiently small,
provided that $\skspnorm$ remains bounded
and $\sepbound$ remains bounded away from zero
as $\skeps\to0$.
\end{proof}

%% file: experiment.tex
\section{Numerical Experiments} \label{sec:experiments}

All experiments were run in MATLAB R2026a on a machine equipped with 1 TiB of
RAM and two Intel Xeon Gold 6226R processors running at 2.90 GHz.
The MATLAB implementation is available
online.\footnote{\url{https://github.com/IzayoiYuuki/sJD-experiments}.}

\begin{table}[t]
  \centering
  \caption{Order $\szA$, number of nonzeros, and relevant spectral properties of test matrices.}
  \label{tab:test_matrices}
  \setlength{\tabcolsep}{7pt}
  \footnotesize
  \begin{filecontents*}{data/matrix_properties.csv}
No,Matrix,n,nnz,lambda_min,lambda_100,delta
1,Si5H12,19896,738598,0.0498101162224502,2.32156742377923,0.000470892420659563
2,SiO,33401,1317655,0.0837246099535325,3.04475354928352,0.00172786044327378
3,mario001,38434,220216,0.114493099483595,0.146648546653182,0.000204205116946993
4,c-65,48066,360428,13.1414051863093,149.322291414491,0.0608933730159436
5,Andrews,60000,760154,0.00699999999999443,1.26786071480446,0.00380749021771254
6,Ga3As3H12,61349,5970947,0.385675115015589,2.38509881613886,0.0228708715895447
7,finan512,74752,596992,0.947468446962991,1.19866442194919,0.00134561691583834
8,Si34H36,97569,5156379,0.0579313421459364,1.10321169264582,4.42950578216639e-07
9,Ga10As10H30,113081,6115633,0.389094012387624,1.66473814696215,0.00402976652462783
10,SiO2,155331,11283503,0.0914091000570151,3.21081272038098,0.000768409402316816
\end{filecontents*}
\pgfplotstabletypeset[
  booktabs,
  multicolumn names=c,
  columns/No/.style={count column={}, column name = {No.}},
  columns/Matrix/.style={
    column type={p{3.5cm}},
    string type, column name={Matrix $\A_{0}$}
  },
  columns/n/.style={count column={$\szA$}},
  columns/nnz/.style={count column={$\operatorname{nnz}(\A)$}},
  columns/lambda_min/.style={spectral column={$\lambda_{1}(\A)$}},
  columns/lambda_100/.style={spectral column={$\lambda_{\nev}(\A)$}},
  columns/delta/.style={spectral column={$\delta$}},
  ]{data/matrix_properties.csv}
\end{table}

\Cref{tab:test_matrices} lists the ten real symmetric matrices from the
SuiteSparse Matrix Collection presented in this section, which were selected
from test problems considered in the literature~\cite{lili26,
  rtka15,
  zhsa08}.
More comprehensive comparisons with ten test matrices are in the supplementary
material.
For each test matrix $\A_{0}$, we form the shifted matrix
\begin{equation*}
\A = \A_{0} + \sigma \I,
\qquad
\sigma = \max\bigl\{0, -1.05\,\widehat{\lambda}_{\min},
10^{-4}\norm{\A_{0}}_{\infty} - \widehat{\lambda}_{\min}\bigr\},
\end{equation*}
where the estimate $\widehat{\lambda}_{\min}$ is obtained using the MATLAB built-in function \texttt{eigs}.
All our numerical experiments are performed on the shifted matrices $\A$.

As a baseline, we use the \bjd{} method in \cref{alg:JD}.
We denote our implementation of \cref{alg:sBJD_blkdiag}, which uses the
decoupled correction equations~\eqref{eq:sbjd_corr_decoupled}, by \sbjdd, and
the variant that uses the coupled correction
equations~\eqref{eq:sbjd_corr_matrix} by \sbjdc.
For either variant, we append \srr{} or \shrr{} to the method name to indicate
whether \cref{alg:sRR} or \cref{alg:sHRR} is used for extraction.

In each experiment, we seek the eigenpairs associated with the
$\nev = 100$ smallest eigenvalues of $\A$. We set the initial
search subspace dimension to \mbox{$\nex = \lceil 1.5 \nev \rceil = 150$}
and use as restart thresholds $\nmax = \beta \nex$
with $\beta \in \{3, 4, 5\}$, giving $\nmax = 450, 600, 750$.
At each restart, all sketched variants retain the first $\mynex$ columns
of the updated basis, with $\mynex = \nex + 1$ if truncation
at $\nex$ would split a $2 \times 2$ Schur block and $\mynex = \nex$
otherwise, as described in \cref{subsec:schur_selection_conv_check}.

We use the sparse sign sketches described in \cref{subsec:whitening}, with $\ze = 8$ nonzero entries per column.
We set the sketch dimension $\skdim = \nu(\nmax + 2)$ for
$\nu \in \{4, 8, 16\}$.
For the three values of $\beta$ considered, the sketch dimensions are
1\,808, 2\,408, and 3\,008 for $\nu = 4$,
3\,616, 4\,816, and 6\,016 for $\nu = 8$, and
7\,232, 9\,632, and 12\,032 for $\nu = 16$.
In each run, we use the same fixed sketching matrix across all iterations.

We solve the correction equations in \bjd{} and the linear systems associated
with $1 \times 1$ Schur blocks in sketched variants using five steps of
GMRES~\cite{saad03}.
For the Sylvester equations associated with $2 \times 2$ Schur blocks, we use
the method in \cref{subsec:decoupled_corr} with five steps of one-sided block
Arnoldi.
Each inner solve uses a zero initial guess and no preconditioning.
We solve the independent correction equations in \bjd{} and \sbjdd{} in
parallel using a MATLAB thread pool with $16$ workers.
In \sbjdc{}, we process the blocks in Schur order.

We declare convergence when $\resnorm \leq \tol$ for \bjd{}
or $\skresnorm \leq \tol$ for the sketched BJD variants, using the relative block
residuals defined in \eqref{eq:sketched-convergence-check}.
We set $\tol = 10^{-10}$ and
the maximum number of outer iterations to 1\,000.
For residual normalization, we estimate $\norm{\A}_{2}$
using the built-in MATLAB function \texttt{normest} with tolerance $10^{-3}$.
We use soft locking~\cite{dsyg18}
with threshold $\tol / 100 = 10^{-12}$.
For \bjd{}, we base locking on individual relative residuals, whereas for
the sketched BJD variants we use the relative sketched residuals of the leading blocks that end at Schur block boundaries.
Locked vectors remain in the search subspace
and participate in subsequent extractions, but
corrections are only computed for the active vectors.
In all experiments we report the relative block residual $\resnorm$
of the computed eigenpairs $(\V,\Lam)$ in the original space.
For sketched variants, this evaluation follows the final RR step.

We run each configuration three times with three distinct random seeds.
For a given combination of test matrix and seed, all methods start from the
same search basis with Gaussian-distributed entries.
For each configuration, we report the accuracy measures, iteration count,
timings, and convergence histories of the run with the median total solver
time.
The total solver time includes estimating $\norm{\A}_{2}$, generating the
sketching matrix, and evaluating the residual, but excludes loading and
shifting the matrix, generating the initial Gaussian block, and initializing
the parallel thread pool.

\subsection{Convergence Behavior} \label{subsec:convergence_behavior}

\def\cformat#1e#2\relax#3{%
  \ifnum#3=1\relax
  \def\ctmp{$\underline{#1\kern0.12em}\kern-0.12em$&$\underline{\cdot 10^{#2}}$}
  \else\def\ctmp{$#1$&$\cdot 10^{#2}$}\fi\ctmp}
\newcommand{\cval}[1]{\expandafter\cformat\expanded{%
  \csname data#1\endcsname\relax{\csname data#1_limit\endcsname}}}
\newcommand{\crow}{\numexpr\thecsvrow-3*((\thecsvrow-2)/3)-1\relax}
\newcommand{\cnu}{&\multicolumn{2}{c}{$\nu=4$}&\multicolumn{2}{c}{$\nu=8$}
  &\multicolumn{2}{c}{$\nu=16$}}

\begin{table}[t]
  \centering
  \caption{Maximum scaled eigenvalue errors $\err_{\nev}$
    in~\eqref{eq:JD_eigs_err} for \bjd{}, \sbjdd\srr, and \sbjdd\shrr.
 Problem numbers follow \cref{tab:test_matrices}.
 Underlining marks runs that reached the limit
 of 1\,000 outer iterations.}

\setlength{\tabcolsep}{5.5pt}
\renewcommand{\arraystretch}{1}
\footnotesize
\begin{filecontents*}{data/correctness_data.csv}
No,beta,BJD,sRR_4,sRR_8,sRR_16,sHRR_4,sHRR_8,sHRR_16,BJD_limit,sRR_4_limit,sRR_8_limit,sRR_16_limit,sHRR_4_limit,sHRR_8_limit,sHRR_16_limit
1,3,1.6e-14,1.2e-14,1.1e-14,1.2e-14,1.2e-14,1.2e-14,1.2e-14,0,0,0,0,0,0,0
1,4,1.5e-14,1.1e-14,1.1e-14,1.3e-14,1.2e-14,1.1e-14,1.1e-14,0,0,0,0,0,0,0
1,5,1.6e-14,1.2e-14,1.2e-14,1.2e-14,1.1e-14,1.1e-14,1.2e-14,0,0,0,0,0,0,0
2,3,3.0e-14,2.1e-14,2.2e-14,2.1e-14,2.1e-14,2.2e-14,2.1e-14,0,0,0,0,0,0,0
2,4,2.4e-14,2.0e-14,2.2e-14,2.2e-14,2.1e-14,2.1e-14,2.1e-14,0,0,0,0,0,0,0
2,5,2.1e-14,2.1e-14,2.0e-14,2.1e-14,2.1e-14,2.2e-14,2.2e-14,0,0,0,0,0,0,0
3,3,8.3e-15,1.1e-12,7.1e-15,7.0e-15,7.2e-15,7.1e-15,7.0e-15,0,1,0,0,0,0,0
3,4,7.7e-15,4.5e-14,7.1e-15,7.1e-15,7.1e-15,7.0e-15,7.0e-15,0,1,0,0,0,0,0
3,5,7.0e-15,5.3e-13,7.0e-15,7.0e-15,7.1e-15,7.0e-15,7.1e-15,0,1,0,0,0,0,0
4,3,1.7e-12,7.8e-12,2.1e-12,1.8e-12,6.3e-12,5.6e-12,2.9e-12,0,0,0,0,0,0,0
4,4,1.9e-12,6.5e-12,1.9e-12,2.5e-12,6.2e-12,3.7e-12,2.3e-12,0,0,0,0,0,0,0
4,5,2.0e-12,3.8e-12,1.3e-12,1.3e-12,1.7e-12,3.0e-12,2.7e-12,0,0,0,0,0,0,0
5,3,1.4e-14,9.5e-15,9.4e-15,9.4e-15,9.0e-15,9.6e-15,9.4e-15,0,0,0,0,0,0,0
5,4,1.1e-14,9.6e-15,9.1e-15,9.5e-15,9.6e-15,9.1e-15,9.0e-15,0,0,0,0,0,0,0
5,5,1.3e-14,9.3e-15,9.1e-15,9.5e-15,9.1e-15,9.3e-15,9.4e-15,0,0,0,0,0,0,0
6,3,1.7e-13,3.1e-13,1.8e-13,1.8e-13,3.1e-13,1.8e-13,1.8e-13,0,1,0,0,0,0,0
6,4,1.8e-13,1.8e-13,1.8e-13,1.8e-13,1.8e-13,1.8e-13,1.8e-13,0,0,0,0,0,0,0
6,5,1.8e-13,2.4e-13,1.8e-13,1.8e-13,1.8e-13,1.8e-13,1.8e-13,0,0,0,0,0,0,0
7,3,2.3e-14,1.8e-12,1.1e-14,9.6e-15,1.2e-14,1.1e-14,1.2e-14,0,1,0,0,0,0,0
7,4,2.1e-14,3.7e-01,1.2e-14,1.1e-14,1.2e-14,1.1e-14,1.2e-14,0,1,0,0,0,0,0
7,5,2.2e-14,1.1e-14,9.8e-15,1.0e-14,1.1e-14,1.1e-14,1.2e-14,0,0,0,0,0,0,0
8,3,1.6e-14,6.9e-12,4.1e-13,3.9e-13,8.2e-14,5.9e-13,1.2e-13,0,0,0,0,0,0,0
8,4,1.7e-14,1.9e-12,2.4e-12,9.2e-14,2.1e-13,1.5e-13,3.2e-13,0,0,0,0,0,0,0
8,5,1.6e-14,2.2e-13,3.4e-13,9.8e-15,1.1e-13,4.1e-13,9.0e-15,0,0,0,0,0,0,0
9,3,2.3e-13,3.0e-12,2.3e-13,2.8e-13,6.1e-13,6.4e-13,8.7e-13,0,1,0,0,0,0,0
9,4,2.2e-13,3.1e-13,2.3e-13,2.3e-13,5.5e-13,3.6e-13,3.6e-13,0,0,0,0,0,0,0
9,5,2.3e-13,2.7e-13,2.3e-13,2.3e-13,1.1e-12,2.3e-13,2.9e-13,0,0,0,0,0,0,0
10,3,4.7e-14,2.9e-09,3.9e-14,3.7e-14,3.8e-14,3.8e-14,3.8e-14,0,1,0,0,0,0,0
10,4,3.8e-14,4.8e-01,3.7e-14,3.6e-14,3.8e-14,3.8e-14,3.7e-14,0,1,0,0,0,0,0
10,5,3.3e-14,3.9e-14,3.8e-14,3.8e-14,3.8e-14,3.8e-14,3.8e-14,0,0,0,0,0,0,0
\end{filecontents*}
\csvreader[head to column names,head to column names prefix=data,
tabular={cc*{7}{r@{\hspace{0.12em}}l}},
table head={\toprule
  \multicolumn{2}{c}{}&\multicolumn{2}{c}{\bjd}
  &\multicolumn{6}{c}{\sbjdd\srr}&\multicolumn{6}{c}{\sbjdd\shrr}\\
  \cmidrule(lr){3-4}\cmidrule(lr){5-10}\cmidrule(lr){11-16}
  &$\beta$&\multicolumn{2}{c}{}\cnu\cnu\\\midrule},
late after line={\\\ifcase\crow\midrule\fi},
late after last line=\\,table foot=\bottomrule]
{data/correctness_data.csv}{}{%
  \ifcase\crow\multirow{3}{*}{\dataNo}\fi&\databeta
  &\cval{BJD}&\cval{sRR_4}&\cval{sRR_8}&\cval{sRR_16}
  &\cval{sHRR_4}&\cval{sHRR_8}&\cval{sHRR_16}}

\label{tab:JD_eigs}
\end{table}

In \cref{tab:JD_eigs}, we report the scaled eigenvalue error~\cite{wylz16}
\begin{equation} \label{eq:JD_eigs_err}
\err_{\nev} = \max_{1 \leq j \leq \nev}
\frac{\abs{\lam_{j}^{\eigs} - \lam_{j}}}
     {\max\{1, \abs{\lam_{j}^{\eigs}}\}},
\end{equation}
where $\lam_{j}^{\eigs}$ and $\lam_{j}$ are the $j$th ordered eigenvalues
as computed by the built-in MATLAB function \texttt{eigs} and by the tested method, respectively, with both lists sorted in nondecreasing order.
\sbjdd\srr{} reaches
the limit of 1\,000 outer iterations only at $\nu = 4$.
This occurs on five, three, and one of the ten problems
for $\beta = 3$, $4$, and $5$, respectively.
\sbjdd\shrr{} satisfies the stopping criterion
for every tested combination of $\beta$ and $\nu$.
For all converged runs in the table,
$\err_{\nev}$ is below $10^{-11}$.
Runs that reach the iteration limit can also yield accurate eigenvalues.
For $\beta = 3$ and $\nu = 4$, for example, \sbjdd\srr{} reaches the limit with $\err_{\nev} = 1.8 \times 10^{-12}$ on the matrix \texttt{finan512}.

\residualgrid{Ga10As10H30}{0}{100}{1e-11}{1e-1}

\Cref{fig:JD_Ga10As10H30_res} shows the residual histories
on \texttt{Ga10As10H30} for all nine combinations of $\beta$ and $\nu$.
Residual histories for the other test problems are provided
in the supplementary material.
With sRR, both sketched variants exhibit pronounced residual spikes
at $\nu = 4$ and $\nu = 8$.
These spikes generally become less frequent as $\beta$ increases.
At $\nu = 4$, \sbjdd\srr{} stagnates above the stopping tolerance
and reaches the limit of 1\,000 outer iterations for $\beta = 3$,
but converges for $\beta = 4$ and $\beta = 5$.
At $\nu = 16$, the pronounced spikes are largely absent.

With sHRR, both variants generally exhibit smoother residual decay,
although local plateaus or transient increases can still occur
on some of the other test problems.
Morgan and Zeng~\cite{moze98} report smoother convergence
with HRR than with RR in restarted Arnoldi when targeting
an interior eigenvalue.
Grigori, Park, and Simunec~\cite{gps26}
also use sHRR to improve eigenvalue selection
in their randomized Jacobi--Davidson method.

Overall, increasing either $\nu$ or $\beta$ can reduce residual spikes in these
experiments.
Both changes increase the sketch dimension, since $\skdim = \nu(\beta\nex +
2)$.
This suggests that a larger sketch dimension helps suppress the spikes observed
with sRR.
For the larger sketches~($\nu = 8$ and $\nu = 16$), both sketched BJD variants,
with either extraction, display a convergence behavior comparable to that of
\bjd.
With smaller sketches~($\nu = 4$), sHRR provides more reliable convergence.

\subsection{Runtime Performance} \label{subsec:runtime_performance}

\Cref{tab:JD_residuals} compares the final relative residuals of \bjd{},
\sbjdd\srr{} and \sbjdd\shrr{}.
For the converged runs, the final relative residuals in the original space are
of the order of $\tol = 10^{-10}$.
\Cref{tab:JD_timings} compares their total runtimes and outer iteration counts.

\sbjdd\srr{} converges in 21 of the 30 configurations
at $\nu = 4$, reducing the total runtime by $6\%$--$41\%$,
but reaches the iteration limit in the remaining nine.
At $\nu = 8$ and $\nu = 16$, it converges in all 30
configurations for each sketch factor and reduces the runtime in 29,
with savings of $15\%$--$49\%$ and $4\%$--$48\%$, respectively.
An exception for both sketch factors is \texttt{Si5H12}~(No.~1)
with $\beta = 5$, where \sbjdd\srr{} takes $3\%$ and $14\%$
longer than \bjd{}, respectively.

\sbjdd\shrr{} converges in all 30 configurations
for each sketch factor.
At $\nu = 4$, it reduces the runtime in $29$ configurations,
with savings of $4\%$--$51\%$.
The only exception is \texttt{Si5H12}~(No.~1) with $\beta = 5$,
where \sbjdd\shrr{} takes $12\%$ longer than \bjd.
At $\nu = 8$ and $\nu = 16$, \sbjdd\shrr{} reduces the runtime
in $28$ and $23$ configurations, respectively.
Among the three sketch factors, $\nu = 4$ gives
the lowest runtime in 29 of the 30 configurations, with nearly identical
runtimes for the three sketch factors in the case of \texttt{SiO2}~(No.~10) with
$\beta = 3$.

\Cref{fig:JD_ratio_cluster} shows the runtime breakdowns for the ten
problems at $\nu = 8$.
The correction times for \bjd{} and the two \sbjdd{} variants are broadly
comparable.
The substantial reductions in overall runtime come from basis orthogonalization
or whitening~(``Orthogonalization/Whitening'') and convergence
checks~(``Residual'').
Basis updates required with sketching can incur additional cost, but the
savings from the other stages usually outweigh this cost.

The extraction cost~(``RR/sRR/sHRR'') depends on the problem and the extraction
procedure.
For \texttt{Si5H12}~(No.~1) and \texttt{mario001}~(No.~3), both sRR and sHRR
cost more than RR.
For \texttt{c-65}~(No.
4), sRR costs more than RR only for $\beta = 5$.
In the remaining configurations, sRR is cheaper than RR.
Although sHRR costs more than sRR in every displayed configuration, it remains
cheaper than RR in 17 of the 30 configurations, including all configurations
for \texttt{Ga3As3H12}~(No.~6), \texttt{Si34H36}~(No.~8),
\texttt{Ga10As10H30}~(No.~9), and \texttt{SiO2}~(No.~10).

Increasing $\nu$ from $8$ to $16$ often reduces the outer iteration count,
especially with sRR, but increases the cost of the operations in the sketched
space.
The reduction in iterations is usually insufficient to offset this additional
cost, so the runtime at $\nu = 8$ is generally shorter than that at $\nu = 16$.
For example, on \texttt{Si5H12}~(No.~1) with $\beta = 4$, \sbjdd\shrr{}
requires 40 iterations for both values of $\nu$, but takes 16 seconds if $\nu =
8$ and 21 seconds if $\nu = 16$.
In some cases, however, the reduction in iterations outweighs the additional
cost of the larger sketch.
For \texttt{Ga10As10H30}~(No.~9) with $\beta = 3$, \sbjdd\srr{} requires 88
iterations for $\nu = 8$ and $75$ for $\nu = 16$.
The corresponding time savings relative to \bjd{} for the same problem and
$\beta$ are $31\%$ and $42\%$, respectively.
Thus, the smoother residual convergence observed for $\nu = 16$ compared with
$\nu = 8$ in \cref{subsec:convergence_behavior} does not necessarily translate
into shorter runtimes.

Increasing $\beta$ generally reduces the outer iteration count but does not
uniformly reduce the runtime.
A larger restart threshold permits a larger search subspace and also increases
the sketch dimension, raising the cost per iteration.
For both extraction procedures and $\nu = 8$ and $\nu = 16$, \texttt{Si5H12}~(No.~1),
\texttt{SiO}~(No.~2), \texttt{mario001}~(No.~3), \texttt{Andrews}~(No.~5), and
\texttt{Si34H36}~(No.~8) are fastest with $\beta = 3$, whereas
\texttt{c-65}~(No.~4) is fastest with $\beta = 5$.
On \texttt{Ga3As3H12}~(No.~6) and \texttt{finan512}~(No.~7), sRR is fastest
with $\beta = 4$ for both sketch factors.
With sHRR, $\beta = 3$ gives the shortest runtime except on
\texttt{Ga3As3H12} with $\nu = 8$, where $\beta = 4$ is marginally faster.

\newcommand{\tv}[2]{\csname csvcol\romannumeral\numexpr4*#1+#2+2\relax\endcsname}
\newcommand{\tstyle}[1]{#1}
\newcommand{\tnum}[2][]{\tstyle{\pgfmathprintnumber[fixed,precision=0,
  1000 sep={},assume math mode,#1]{#2}}}
\newcommand{\ttime}[1]{$\tnum{\tv{#1}{2}}$\,%
  \makebox[2.55em][r]{($\tnum[fixed zerofill,precision=2]{\tv{#1}{3}}$)}}
\newcommand{\tval}[1]{%
  \ifnum\tv{#1}{4}=1\relax$-$\else\tv{#1}{1}\fi&%
  \ifnum\tv{#1}{4}=1\relax\underline{\ttime{#1}}\else\ttime{#1}\fi}
\newcommand{\trow}{\numexpr\thecsvrow-3*((\thecsvrow-2)/3)-1\relax}
\newcommand{\tnu}{&\multicolumn{2}{c}{$\nu=4$}&\multicolumn{2}{c}{$\nu=8$}
  &\multicolumn{2}{c}{$\nu=16$}}
\newcommand{\thead}{&\multicolumn{1}{c@{\hspace{2.5pt}}}{it}&\multicolumn{1}{c}{time ($\times$)}}

\begin{table}[t]
  \centering
  \caption{Outer iterations (it) and total runtime (seconds) for trials with
    median total runtime.
    Parentheses give the speedup relative to \bjd{} on the same problem.
    Dashes replace iteration counts and underlining marks runtimes and speedups for
    runs that reached the limit of 1\,000 outer iterations.}
  \label{tab:JD_timings}
  \setlength{\tabcolsep}{1pt}
  \renewcommand{\arraystretch}{1}
  \scriptsize
  \begin{filecontents*}{data/performance_data.csv}
No,beta,BJD_iter,BJD_time,BJD_speedup,BJD_limit,sRR_4_iter,sRR_4_time,sRR_4_speedup,sRR_4_limit,sRR_8_iter,sRR_8_time,sRR_8_speedup,sRR_8_limit,sRR_16_iter,sRR_16_time,sRR_16_speedup,sRR_16_limit,sHRR_4_iter,sHRR_4_time,sHRR_4_speedup,sHRR_4_limit,sHRR_8_iter,sHRR_8_time,sHRR_8_speedup,sHRR_8_limit,sHRR_16_iter,sHRR_16_time,sHRR_16_speedup,sHRR_16_limit
1,3,42,1.47887509999999995e+01,1.00000000000000000e+00,0,49,1.18344079999999998e+01,1.24964011719048385e+00,0,41,1.16937850000000001e+01,1.26466759907078852e+00,0,39,1.37669420000000002e+01,1.07422192960499130e+00,0,44,1.31245729999999998e+01,1.12679863946811820e+00,0,44,1.38509770000000003e+01,1.06770453809864807e+00,0,43,1.80145400000000002e+01,8.20934145418090067e-01,0
1,4,39,1.50828159999999993e+01,1.00000000000000000e+00,0,43,1.30870189999999997e+01,1.15250203273946483e+00,0,36,1.28531209999999998e+01,1.17347498712569487e+00,0,35,1.44417810000000006e+01,1.04438753087309655e+00,0,41,1.44723860000000002e+01,1.04217894685782975e+00,0,40,1.61344090000000016e+01,9.34822961287271048e-01,0,40,2.07438929999999999e+01,7.27096692988148385e-01,0
1,5,37,1.47868729999999999e+01,1.00000000000000000e+00,0,39,1.38380290000000006e+01,1.06856785746004723e+00,0,33,1.51694390000000006e+01,9.74780478038772547e-01,0,32,1.68838900000000010e+01,8.75797757507304264e-01,0,38,1.66113420000000005e+01,8.90167272457577430e-01,0,37,1.84664469999999987e+01,8.00742720026218380e-01,0,38,2.39898099999999985e+01,6.16381413608527939e-01,0
2,3,47,3.00448039999999992e+01,1.00000000000000000e+00,0,51,2.01883760000000017e+01,1.48822292590548133e+00,0,42,1.84274810000000002e+01,1.63043467525485442e+00,0,42,1.98515459999999990e+01,1.51347426543000729e+00,0,47,2.11053159999999984e+01,1.42356570259360260e+00,0,47,2.14685769999999998e+01,1.39947813029247348e+00,0,46,2.64379179999999998e+01,1.13642851906871023e+00,0
2,4,44,3.02508340000000011e+01,1.00000000000000000e+00,0,43,2.01497630000000001e+01,1.50129974233443853e+00,0,39,1.97051389999999991e+01,1.53517485971552925e+00,0,38,2.20663680000000006e+01,1.37090227082227578e+00,0,43,2.22188720000000011e+01,1.36149278865281720e+00,0,43,2.34306890000000010e+01,1.29107744121395651e+00,0,43,2.84463079999999984e+01,1.06343621112448061e+00,0
2,5,41,3.14296429999999987e+01,1.00000000000000000e+00,0,39,2.11763399999999997e+01,1.48418673859599903e+00,0,37,2.18391759999999984e+01,1.43914051519159880e+00,0,36,2.39967840000000017e+01,1.30974396402451254e+00,0,41,2.36585639999999984e+01,1.32846790701244588e+00,0,42,2.76927860000000017e+01,1.13493972762437112e+00,0,42,3.38170890000000028e+01,9.29401197128469470e-01,0
3,3,85,4.83969609999999975e+01,1.00000000000000000e+00,0,1000,3.30129396999999983e+02,1.46599973949002788e-01,1,90,3.31698900000000023e+01,1.45906305387205060e+00,0,86,3.54168620000000018e+01,1.36649489161405646e+00,0,85,3.27695089999999993e+01,1.47689002602999020e+00,0,84,3.35918339999999986e+01,1.44073589432479343e+00,0,84,4.16240570000000005e+01,1.16271609468534010e+00,0
3,4,74,4.43928069999999977e+01,1.00000000000000000e+00,0,1000,3.72854375000000005e+02,1.19062052041095129e-01,1,77,3.49024220000000014e+01,1.27191193207164810e+00,0,76,3.81638680000000008e+01,1.16321561011582997e+00,0,75,3.37686679999999981e+01,1.31461528183462839e+00,0,77,3.82814690000000013e+01,1.15964220181832611e+00,0,76,4.77762519999999995e+01,9.29181447720093145e-01,0
3,5,68,4.55219930000000019e+01,1.00000000000000000e+00,0,1000,4.06355101999999988e+02,1.12025154294728174e-01,1,71,3.77165600000000012e+01,1.20694975893877920e+00,0,71,4.23782250000000005e+01,1.07418356951004923e+00,0,71,3.73341440000000020e+01,1.21931262171164279e+00,0,71,4.29714299999999980e+01,1.05935485507463922e+00,0,71,5.32774369999999990e+01,8.54432862451697916e-01,0
4,3,116,8.60672150000000045e+01,1.00000000000000000e+00,0,129,5.24338100000000011e+01,1.64144499512814357e+00,0,124,5.13384690000000035e+01,1.67646633560498270e+00,0,118,5.52716369999999984e+01,1.55716782913449814e+00,0,120,5.21567379999999972e+01,1.65016483584537066e+00,0,114,5.27894450000000006e+01,1.63038681312144895e+00,0,112,5.92778289999999970e+01,1.45192927021669438e+00,0
4,4,87,6.42405080000000055e+01,1.00000000000000000e+00,0,87,4.02013060000000024e+01,1.59797067289306471e+00,0,87,4.34141610000000000e+01,1.47971322076223033e+00,0,88,4.77498119999999986e+01,1.34535624977958035e+00,0,82,4.18333530000000025e+01,1.53562895137762445e+00,0,82,4.47135099999999994e+01,1.43671360177270824e+00,0,82,5.47810860000000019e+01,1.17267678848133827e+00,0
4,5,67,5.73843290000000010e+01,1.00000000000000000e+00,0,71,3.83155829999999966e+01,1.49767599777876281e+00,0,71,4.00761019999999988e+01,1.43188399410701184e+00,0,71,4.55153219999999976e+01,1.26076948329619642e+00,0,66,4.05396610000000024e+01,1.41551082531252548e+00,0,67,4.40300549999999973e+01,1.30329905333981544e+00,0,68,5.41895979999999966e+01,1.05895469089842686e+00,0
5,3,36,3.69805199999999985e+01,1.00000000000000000e+00,0,39,2.20615050000000004e+01,1.67624647547844075e+00,0,36,2.12724429999999991e+01,1.73842374380789266e+00,0,35,2.22380560000000003e+01,1.66293852304356093e+00,0,42,2.61000480000000010e+01,1.41687555517139274e+00,0,42,2.78721539999999983e+01,1.32679088957387359e+00,0,42,2.98127829999999996e+01,1.24042495462433000e+00,0
5,4,34,3.64996250000000018e+01,1.00000000000000000e+00,0,35,2.19888119999999994e+01,1.65991800739394213e+00,0,33,2.15952309999999983e+01,1.69017062146730468e+00,0,33,2.36002499999999991e+01,1.54657789642058896e+00,0,38,2.74916020000000003e+01,1.32766453551888319e+00,0,39,2.90836439999999996e+01,1.25498802694737988e+00,0,39,3.41243699999999990e+01,1.06960582715519736e+00,0
5,5,32,3.64180629999999965e+01,1.00000000000000000e+00,0,32,2.25807099999999998e+01,1.61279530183063313e+00,0,31,2.30887509999999985e+01,1.57730762482561304e+00,0,31,2.55849639999999994e+01,1.42341662079336895e+00,0,37,2.80393590000000010e+01,1.29881938456581669e+00,0,38,3.28964590000000001e+01,1.10705115708654223e+00,0,37,3.79714650000000020e+01,9.59090280030017173e-01,0
6,3,78,1.06832323000000002e+02,1.00000000000000000e+00,0,1000,6.51786212999999975e+02,1.63907000285076626e-01,1,81,7.60390390000000025e+01,1.40496676976677737e+00,0,74,7.28774319999999989e+01,1.46591777547814806e+00,0,76,6.82285140000000041e+01,1.56580169692688886e+00,0,74,7.30864880000000028e+01,1.46172467611249846e+00,0,74,7.68927790000000044e+01,1.38936743331906354e+00,0
6,4,67,9.84574049999999943e+01,1.00000000000000000e+00,0,76,7.52111450000000019e+01,1.30907999073807457e+00,0,67,6.63394789999999972e+01,1.48414498401472228e+00,0,65,6.86555730000000040e+01,1.43407739092061748e+00,0,67,6.60668280000000010e+01,1.49026989762547690e+00,0,68,7.27691920000000039e+01,1.35300945762871727e+00,0,68,7.88002749999999992e+01,1.24945509390671528e+00,0
6,5,62,9.84794339999999977e+01,1.00000000000000000e+00,0,65,6.91144769999999937e+01,1.42487418374011576e+00,0,62,6.67999829999999974e+01,1.47424339913379909e+00,0,58,7.06643870000000049e+01,1.39362185367857205e+00,0,63,6.96964269999999999e+01,1.41297679434843904e+00,0,64,7.44603520000000003e+01,1.32257545599569548e+00,0,63,8.02349889999999988e+01,1.22738764256576394e+00,0
7,3,97,1.17830674000000002e+02,1.00000000000000000e+00,0,1000,5.88817813000000001e+02,2.00113976511101244e-01,1,93,6.04739530000000016e+01,1.94845331179193781e+00,0,89,6.11956690000000023e+01,1.92547407235632972e+00,0,87,5.73291499999999985e+01,2.05533614225921735e+00,0,85,5.76736539999999991e+01,2.04305893294016006e+00,0,85,6.39630849999999995e+01,1.84216683732499775e+00,0
7,4,88,1.04883831999999998e+02,1.00000000000000000e+00,0,1000,7.39498514000000000e+02,1.41831024693580388e-01,1,79,5.76879640000000009e+01,1.81812330904935382e+00,0,76,6.04086149999999975e+01,1.73623964065390357e+00,0,78,5.77136160000000018e+01,1.81731520686556869e+00,0,77,5.86548469999999966e+01,1.78815285290915527e+00,0,78,6.74311869999999942e+01,1.55542022417609238e+00,0
7,5,78,1.01807361999999998e+02,1.00000000000000000e+00,0,83,6.30305499999999981e+01,1.61520662599326825e+00,0,72,5.93101330000000004e+01,1.71652560617255734e+00,0,71,6.31893870000000035e+01,1.61114653636377247e+00,0,72,5.86105480000000014e+01,1.73701433400690930e+00,0,73,6.42296180000000021e+01,1.58505320707340958e+00,0,71,7.51534929999999974e+01,1.35465908417590120e+00,0
8,3,56,9.47787000000000006e+01,1.00000000000000000e+00,0,79,6.47833959999999962e+01,1.46300913277223077e+00,0,61,5.68943489999999983e+01,1.66587194802070782e+00,0,54,5.61675889999999995e+01,1.68742688955368902e+00,0,65,6.20880300000000034e+01,1.52652129565070749e+00,0,61,6.24682150000000007e+01,1.51723080289712131e+00,0,61,6.76498040000000032e+01,1.40101958018976669e+00,0
8,4,53,9.41184089999999998e+01,1.00000000000000000e+00,0,70,6.27667130000000029e+01,1.49949558454654142e+00,0,59,5.88367879999999985e+01,1.59965239774815715e+00,0,51,5.74108230000000006e+01,1.63938442408324292e+00,0,62,6.37298600000000022e+01,1.47683376363921082e+00,0,62,6.60316159999999996e+01,1.42535371237923369e+00,0,59,7.04379729999999995e+01,1.33618849310158305e+00,0
8,5,49,9.53261830000000003e+01,1.00000000000000000e+00,0,61,6.06923109999999966e+01,1.57064678258832502e+00,0,53,6.23300500000000000e+01,1.52937761160146679e+00,0,48,6.11611290000000025e+01,1.55860731413247788e+00,0,59,6.53372059999999948e+01,1.45898774734873116e+00,0,53,7.05325239999999951e+01,1.35152093805688867e+00,0,55,7.78043590000000052e+01,1.22520362901518154e+00,0
9,3,79,1.65018518000000000e+02,1.00000000000000000e+00,0,1000,9.20450644000000011e+02,1.79280137480136298e-01,1,88,1.13098607000000001e+02,1.45906764351217877e+00,0,75,9.60581770000000006e+01,1.71790182942988801e+00,0,77,9.70912340000000000e+01,1.69962324302109491e+00,0,79,1.03304604999999995e+02,1.59739750227010702e+00,0,81,1.13636635999999996e+02,1.45215947786416355e+00,0
9,4,68,1.49624935999999991e+02,1.00000000000000000e+00,0,83,1.07402298999999999e+02,1.39312600747959769e+00,0,73,9.58438759999999945e+01,1.56113193919661586e+00,0,68,9.20209789999999970e+01,1.62598722189208611e+00,0,72,9.70687970000000035e+01,1.54143185683036732e+00,0,73,1.01712034000000003e+02,1.47106424004852743e+00,0,72,1.08631015000000005e+02,1.37736847989499123e+00,0
9,5,63,1.44713736000000011e+02,1.00000000000000000e+00,0,80,1.04757102000000003e+02,1.38142171974173178e+00,0,66,9.32579080000000005e+01,1.55175833453180201e+00,0,63,9.33074880000000064e+01,1.55093379000836462e+00,0,67,9.43504389999999944e+01,1.53378974739057683e+00,0,70,1.06383397000000002e+02,1.36030376995763747e+00,0,69,1.14746826999999996e+02,1.26115675512317238e+00,0
10,3,81,2.63072826000000020e+02,1.00000000000000000e+00,0,1000,1.93979899599999999e+03,1.35618600969726472e-01,1,76,1.49096985999999987e+02,1.76444093913474576e+00,0,72,1.45681930999999992e+02,1.80580271138772885e+00,0,77,1.51171328999999986e+02,1.74022963044798029e+00,0,74,1.52010409000000010e+02,1.73062376274508933e+00,0,73,1.50734499000000000e+02,1.74527283233282926e+00,0
10,4,72,2.43283264000000003e+02,1.00000000000000000e+00,0,1000,1.97760050799999999e+03,1.23019418237325817e-01,1,66,1.37990818999999988e+02,1.76303949612763744e+00,0,64,1.38471516000000008e+02,1.75691919195858293e+00,0,69,1.42516378000000003e+02,1.70705477794278493e+00,0,67,1.46129945999999990e+02,1.66484194827527010e+00,0,67,1.49548890000000000e+02,1.62678080726643981e+00,0
10,5,67,2.45995215999999999e+02,1.00000000000000000e+00,0,71,1.44339248999999995e+02,1.70428499319682625e+00,0,62,1.29843108999999998e+02,1.89455734612762550e+00,0,61,1.36346170999999998e+02,1.80419599755390281e+00,0,65,1.38864782999999989e+02,1.77147301630824594e+00,0,65,1.45328827999999987e+02,1.69268010611081254e+00,0,63,1.53546393999999992e+02,1.60209047957192663e+00,0
\end{filecontents*}
\csvreader[tabular={@{}cc*{7}{r@{\hspace{2.5pt}}r}@{}},
    table head={\toprule
      &&\multicolumn{2}{c}{\bjd}&\multicolumn{6}{c}{\sbjdd\srr}&\multicolumn{6}{c}{\sbjdd\shrr}\\
      \cmidrule(lr){3-4}\cmidrule(lr){5-10}\cmidrule(lr){11-16}
      & &\multicolumn{2}{c}{}\tnu\tnu\\
      \cmidrule(lr){5-6}\cmidrule(lr){7-8}\cmidrule(lr){9-10}
      \cmidrule(lr){11-12}\cmidrule(lr){13-14}\cmidrule(lr){15-16}
      &$\beta$\thead\thead\thead\thead\thead\thead\thead\\\midrule},
    late after line={\\\ifcase\trow\midrule\fi},
    late after last line=\\,table foot=\bottomrule]
    {data/performance_data.csv}{}{%
      \ifcase\trow\multirow{3}{*}{\csvcoli}\fi&\csvcolii
      &\tval{0}&\tval{1}&\tval{2}&\tval{3}
      &\tval{4}&\tval{5}&\tval{6}}
\end{table}

\def\rformat#1e#2\relax#3{%
  \pgfmathprintnumberto[fixed,fixed zerofill,precision=1,1000 sep={},
    assume math mode]{#1}\rmantissa
  \edef\rexponent{\number\numexpr#2\relax}%
  \ifdim#1pt<9.95pt\relax\else
    \def\rmantissa{1.0}\edef\rexponent{\number\numexpr#2+1\relax}\fi
  \edef\rtmp{\noexpand\rmark{\rmantissa}{\rexponent}{#3}}\rtmp}
\newcommand{\rmark}[3]{%
  \ifnum#3=1\relax
    \def\rtmp{$\underline{#1\kern0.12em}\kern-0.12em$&$\underline{\cdot 10^{#2}}$}
  \else\def\rtmp{$#1$&$\cdot 10^{#2}$}\fi\rtmp}
\newcommand{\rval}[1]{\expandafter\rformat\expanded{%
  \csname data#1\endcsname\relax{\csname data#1_limit\endcsname}}}
\newcommand{\rrow}{\numexpr\thecsvrow-3*((\thecsvrow-2)/3)-1\relax}
\newcommand{\rnu}{&\multicolumn{2}{c}{$\nu=4$}&\multicolumn{2}{c}{$\nu=8$}
  &\multicolumn{2}{c}{$\nu=16$}}

\begin{table}[t]
  \centering
  \caption{Final relative residuals in the original space for trials with median
    total runtime.
    Underlining marks runs that reached the limit of 1\,000 outer iterations.}
  \label{tab:JD_residuals}
  \setlength{\tabcolsep}{5.5pt}
  \renewcommand{\arraystretch}{1}
  \footnotesize
  \begin{filecontents*}{data/residual_data.csv}
No,beta,BJD,sRR_4,sRR_8,sRR_16,sHRR_4,sHRR_8,sHRR_16,BJD_limit,sRR_4_limit,sRR_8_limit,sRR_16_limit,sHRR_4_limit,sHRR_8_limit,sHRR_16_limit
1,3,6.30044734590744407e-11,1.03152654930248475e-10,5.25323046522595110e-11,6.56054107766913369e-11,8.00055080637922158e-11,5.17035193103505488e-11,7.45704242313278243e-11,0,0,0,0,0,0,0
1,4,9.24715620565386885e-11,1.00238188343276512e-10,8.44506359624845887e-11,7.11459870320586882e-11,9.63804436313539242e-11,7.01704969586048039e-11,4.50021847621791189e-11,0,0,0,0,0,0,0
1,5,6.82404061217389012e-11,6.34987405424492745e-11,8.26997962910624538e-11,8.51389184279422632e-11,6.51388382024523083e-11,7.20482277008019328e-11,4.92768567368643523e-11,0,0,0,0,0,0,0
2,3,6.08749376317884986e-11,6.58797714651109663e-11,1.03822231441509189e-10,5.01402311700852831e-11,7.21103260574944723e-11,5.98141125787088627e-11,9.24814673732320095e-11,0,0,0,0,0,0,0
2,4,8.36082108810056783e-11,1.15366065399459820e-10,6.87504780978225858e-11,6.57908230802154940e-11,9.66852388877573576e-11,8.00852913270502381e-11,8.57480260810401632e-11,0,0,0,0,0,0,0
2,5,9.24382460588166661e-11,1.14448729355721668e-10,4.88996114322801958e-11,9.44788041673635187e-11,1.09578053608124257e-10,4.46477907959191367e-11,5.35447951368577421e-11,0,0,0,0,0,0,0
3,3,9.90122269028887008e-11,1.33803616732739888e-08,9.42599515721100197e-11,7.99007388220211409e-11,7.68782412348508669e-11,7.43349425949352056e-11,9.35579175349278446e-11,0,1,0,0,0,0,0
3,4,6.13019116271611372e-11,4.84190872353515070e-09,8.44762800720653450e-11,1.02443865511241975e-10,1.13622016074088427e-10,1.01556925522929894e-10,8.39440313987673108e-11,0,1,0,0,0,0,0
3,5,7.29949415196586686e-11,3.51856725689197139e-08,7.53827166360026874e-11,7.78446940266309068e-11,7.92596284715331430e-11,9.60160788067536388e-11,9.51180866150728891e-11,0,1,0,0,0,0,0
4,3,8.20597986899271137e-11,9.84369531418774922e-11,8.14453926778693967e-11,8.22554662953960991e-11,1.01087400004894992e-10,9.32087833713271760e-11,9.21337693726115919e-11,0,0,0,0,0,0,0
4,4,9.12436974404254103e-11,1.14625914135632859e-10,8.84505162979222706e-11,8.49131400775226794e-11,1.16980245539913528e-10,9.20414118783324986e-11,8.64932305562851854e-11,0,0,0,0,0,0,0
4,5,8.05740956769630281e-11,9.66748034800467989e-11,9.34343129584313139e-11,9.82774181414084171e-11,9.18467892889084929e-11,1.01171596981298592e-10,8.00509577626054921e-11,0,0,0,0,0,0,0
5,3,5.88690325284578499e-11,7.37368503069538907e-11,4.65701109900723979e-11,7.29406717217685816e-11,5.25163507981173661e-11,5.62295612923818068e-11,9.27394074243258000e-11,0,0,0,0,0,0,0
5,4,5.03414651574089905e-11,6.85176365028752819e-11,5.76908773198767582e-11,5.64207173625532603e-11,8.93847428087552450e-11,6.82921990852492085e-11,4.96120908494281344e-11,0,0,0,0,0,0,0
5,5,8.87010696953605718e-11,6.33116196803030333e-11,9.56787481945527125e-11,8.28397983322019327e-11,9.32340380531253668e-11,3.51762485357930333e-11,8.87581587466251071e-11,0,0,0,0,0,0,0
6,3,6.91066187431568018e-11,5.87878297133345013e-10,1.08492941979060346e-10,8.15408320228551287e-11,8.19525272234308186e-11,9.50368715355706751e-11,8.34622124301604909e-11,0,1,0,0,0,0,0
6,4,8.04713444222564269e-11,1.05582558033010519e-10,9.60005347428410731e-11,8.46220430411262416e-11,9.82274075045614996e-11,7.33739769498660979e-11,7.27546731456873505e-11,0,0,0,0,0,0,0
6,5,6.36591157577594694e-11,1.30390208089016103e-10,8.71270012108591896e-11,7.96791246749243349e-11,8.05844729291991799e-11,7.79378210151486693e-11,7.33884655948064666e-11,0,0,0,0,0,0,0
7,3,8.35595668679661890e-11,1.71225730577655196e-08,8.15787641591268169e-11,1.01953773650078110e-10,9.91489556715576818e-11,8.34480818623711156e-11,7.80390416727251237e-11,0,1,0,0,0,0,0
7,4,8.28252702333049829e-11,3.12655157621967482e-03,7.62856650246005202e-11,9.35032101621664377e-11,9.84252387257344653e-11,9.30203007815880693e-11,8.55653648881633860e-11,0,1,0,0,0,0,0
7,5,9.34242423931475764e-11,9.50963961283904255e-11,9.62594276928384785e-11,8.45226599339869740e-11,9.68184861903500787e-11,8.17095840785363147e-11,9.61176677632640732e-11,0,0,0,0,0,0,0
8,3,6.10185523223430216e-11,8.19324834285844804e-11,6.84126625396356209e-11,9.02927941852086889e-11,9.73913068398371515e-11,7.83779419424438225e-11,7.91739339973094585e-11,0,0,0,0,0,0,0
8,4,9.06549303113658214e-11,9.96047983640790758e-11,8.29470976333072417e-11,7.48409186489614575e-11,1.18383124413061715e-10,7.54661667240430638e-11,5.73753475515200260e-11,0,0,0,0,0,0,0
8,5,8.62787041306912925e-11,1.00814417967536654e-10,7.27093323410753392e-11,8.01248248499257495e-11,8.86412256073642600e-11,9.73676180039836149e-11,7.39736049614663964e-11,0,0,0,0,0,0,0
9,3,8.33356454329168447e-11,9.24512246976134191e-10,8.78854836244234092e-11,9.19775683546516911e-11,9.03320079429247790e-11,9.97213530422900788e-11,9.01408768971285820e-11,0,1,0,0,0,0,0
9,4,6.99195395685386072e-11,8.28840933024769374e-11,8.02654277575509925e-11,8.44757749704983830e-11,1.03377824137146009e-10,7.68839990668232932e-11,9.40307020755172750e-11,0,0,0,0,0,0,0
9,5,8.67283784637564595e-11,2.47883954042654107e-10,5.94001611190528410e-11,8.59891169482331043e-11,1.00996644792227361e-10,7.37610857128754045e-11,8.84616552782283929e-11,0,0,0,0,0,0,0
10,3,7.38053472468453100e-11,5.30164523350910596e-08,8.52503547433673905e-11,7.17092702428495091e-11,8.05624716072009395e-11,8.29570400001768237e-11,8.82761712190392074e-11,0,1,0,0,0,0,0
10,4,8.01968180310349151e-11,2.19083556943039642e-03,1.02074337169187689e-10,9.44014011275318563e-11,1.10205664205113499e-10,1.00142164301935216e-10,7.85247428534989806e-11,0,1,0,0,0,0,0
10,5,9.94675322238923337e-11,1.05358708078769775e-10,8.85912229789869139e-11,8.54739181272782451e-11,1.10865807260502016e-10,7.61755865347145963e-11,7.45072327101598250e-11,0,0,0,0,0,0,0
\end{filecontents*}
\csvreader[head to column names,head to column names prefix=data,
    tabular={cc*{7}{r@{\hspace{0.12em}}l}},
    table head={\toprule
      \multicolumn{2}{c}{}&\multicolumn{2}{c}{\bjd}
      &\multicolumn{6}{c}{\sbjdd\srr}&\multicolumn{6}{c}{\sbjdd\shrr}\\
      \cmidrule(lr){3-4}\cmidrule(lr){5-10}\cmidrule(lr){11-16}
      &$\beta$&\multicolumn{2}{c}{}\rnu\rnu\\\midrule},
    late after line={\\\ifcase\rrow\midrule\fi},
    late after last line=\\,table foot=\bottomrule]
    {data/residual_data.csv}{}{%
      \ifcase\rrow\multirow{3}{*}{\dataNo}\fi&\databeta
      &\rval{BJD}&\rval{sRR_4}&\rval{sRR_8}&\rval{sRR_16}
      &\rval{sHRR_4}&\rval{sHRR_8}&\rval{sHRR_16}}
\end{table}

\begin{figure}[t]
  \centering
  \rtgroup
  {data/timings_beta_3_nu_8.csv}
  {data/timings_beta_4_nu_8.csv}
  {data/timings_beta_5_nu_8.csv}
  {8}
\label{fig:JD_ratio_cluster}
\end{figure}

%% file: conclusion.tex
\section{Conclusions} \label{sec:conclusions}

We have developed a sketched block Jacobi--Davidson method
for computing a few eigenpairs of large sparse symmetric matrices.
The method combines basis whitening,
sketched extraction using either sRR or sHRR,
and correction equations based on sketched projectors.
For both extraction procedures,
a real Schur formulation keeps the iterations in real arithmetic,
even when the projected matrix has complex eigenpairs.
Retaining the diagonal Schur blocks while omitting the coupling between them
yields independent correction problems that can be solved in parallel,
while preserving the coupling within each $2 \times 2$ block.
For sRR extraction,
we have established
local quadratic convergence for coupled sBJD
and
local linear convergence for decoupled sBJD
under suitable assumptions on embedding and separation.

In our numerical experiments, decoupled sBJD with sHRR converges
in all tested configurations,
whereas the sRR variant reaches the iteration limit
in some cases for the smallest sketches tested.
For converged runs, the final relative residuals in the original space
are of the order of the prescribed tolerance,
and the scaled eigenvalue errors are below $10^{-11}$.

With sRR and $\nu = 8$, decoupled sBJD reduces the total runtime
relative to BJD by $15\%$--$49\%$ in 29 of the 30 tested configurations.
With sHRR and $\nu = 4$, the corresponding savings
are $4\%$--$51\%$ in the same 29 configurations.
Compared with sRR, sHRR generally yields smoother residual histories
and more reliable convergence with smaller sketches,
but incurs a higher extraction cost.
The main runtime savings come from orthogonalization and convergence checks.
Increasing either the sketch dimension or the restart threshold
can reduce the iteration count, but not necessarily the runtime.

Future work should
extend our convergence analysis to sHRR extraction and
develop a high-performance implementation of sBJD
with parallel scalability and efficient block operations.
Another direction is to explore real-arithmetic sketched variants
of other eigensolvers, such as the locally optimal block preconditioned
conjugate gradient (LOBPCG)~\cite{knya01}
or the Krylov--Schur method~\cite{stew02}.

%% file: acknowledgment.tex
\section*{Acknowledgments}
SG acknowledges funding from the UK's Engineering and Physical Sciences
Research Council (EPSRC grant EP/Z533786/1)
and the Royal Society (RS Industry Fellowship IF/R1/231032).
JL thanks the China Scholarship Council~(CSC)
for supporting his visit to the University of Manchester.
MF and YL acknowledge funding from the UK's Engineering and Physical Sciences
Research Council (EPSRC grant UKRI2774).
MF is a member of the INdAM group GNCS.
We thank Yuejia Zhang for valuable discussions.
We also acknowledge the use of GPT-6 to help compute the bounds in \cref{thm:coupled_sjd_quadratic}, \cref{lem:schur_coupling_bound}, and \cref{thm:decoupled_sjd_linear}.

%% file: supplement.tex
\residualgrid{Si5H12}{0}{50}{1e-11}{1e0}
\residualgrid{SiO}{0}{50}{1e-11}{1e0}
\residualgrid{mario001}{0}{100}{1e-11}{1e0}
\residualgrid{c-65}{0}{150}{1e-11}{1e-1}
\residualgrid{Andrews}{0}{50}{1e-11}{1e0}
\residualgrid{Ga3As3H12}{0}{100}{1e-11}{1e-1}
\residualgrid{finan512}{0}{100}{1e-11}{1e-1}
\residualgrid{Si34H36}{0}{80}{1e-11}{1e0}
\residualgrid{Ga10As10H30}{0}{100}{1e-11}{1e-1}
\residualgrid{SiO2}{0}{100}{1e-11}{1e0}

\begin{figure}[t]
  \centering
  \rtgroup
  {data/timings_beta_3_nu_4.csv}
  {data/timings_beta_4_nu_4.csv}
  {data/timings_beta_5_nu_4.csv}
  {4}
\end{figure}

\begin{figure}[t]
  \centering
  \rtgroup
  {data/timings_beta_3_nu_16.csv}
  {data/timings_beta_4_nu_16.csv}
  {data/timings_beta_5_nu_16.csv}
  {16}
\end{figure}